\documentclass[12pt,letterpaper]{amsart}
\usepackage[T1]{fontenc}
\usepackage{lmodern,amsmath,amssymb,mathtools,microtype,booktabs}
\usepackage[margin=1.08in,headheight=15pt,headsep=19pt]{geometry}
\usepackage[dvipsnames]{xcolor}
\usepackage[bookmarksnumbered,colorlinks,linkcolor=MidnightBlue,citecolor=MidnightBlue,urlcolor=MidnightBlue]{hyperref}
\hypersetup{pdftitle={The moving point and the Virasoro equations for the Kiem--Li theory, draft 11}}
\allowdisplaybreaks[2]
\newtheorem{thm}{Theorem}[section]
\newtheorem{lem}[thm]{Lemma}
\newtheorem{prop}[thm]{Proposition}

\theoremstyle{definition}
\newtheorem{remark}[thm]{Remark}

\newcommand{\C}{\mathbb C}

\newcommand{\one}{\mathbf 1}
\newcommand{\cA}{\mathcal A}
\newcommand{\M}{\overline{\mathcal M}}

\newcommand{\dd}{\partial}
\newcommand{\st}{\mathrm{st}}
\newcommand{\wt}{\operatorname{wt}}
\newcommand{\age}{\operatorname{age}}
\newcommand{\Fix}{\operatorname{Fix}}
\newcommand{\Jac}{\operatorname{Jac}}
\newcommand{\str}{\operatorname{str}}
\newcommand{\diag}{\operatorname{diag}}

\newcommand{\arx}[1]{\href{https://arxiv.org/abs/#1}{\mbox{arXiv\!:\!#1}}}
\numberwithin{equation}{section}
\newcommand{\OO}{\mathcal O}
\newcommand{\VV}{\mathbb V}

\newcommand{\RR}{\mathrm R}
\newcommand{\Sym}{\operatorname{Sym}}
\newcommand{\fib}{\operatorname{fib}}
\newcommand{\CT}{\operatorname{CT}}

\newcommand{\rk}{\operatorname{rk}}
\newcommand{\Tot}{\operatorname{Tot}}
\newcommand{\bpartial}{\overline\partial}
\newcommand{\Aform}{\mathsf A}

\newcommand{\PP}{\mathbb P}

\newcommand{\res}{\operatorname{res}}

\newcommand{\dR}{\mathrm d}
\newcommand{\bigo}{\bigoplus}

\newcommand{\tw}{\mathcal P}
\newcommand{\fl}{\mathrm{fl}}
\newcommand{\ang}[1]{\left\langle #1\right\rangle}

\title[The moving point and the Kiem--Li theory]{The moving point and the Virasoro equations\\
for the Kiem--Li theory}
\author[Tseng]{Hsian-Hua Tseng}
\address{\begin{tabular}{@{}l}
Department of Mathematics, Ohio State University, 100 Math Tower, 231 West 18th Ave., \\ Columbus,  OH 43210, USA  \end{tabular}}

\date{December 31, 2026}
\begin{document}
\begin{abstract}
We give an all-genus proof of the Virasoro equations for the
Kiem--Li cosection operation with stabilization factor
$|G|^g/\deg(\mathrm{st})$, the spin sign and the metric determined
by the unit triple. The argument includes invariant broad states.
We compare two specializations of a Koszul class over the
third infinitesimal neighborhood of a moving point. On the ordinary fiber we
identify the supported trace with the cosection operation by
relative periods. On a nodal curve we compare the adjoints before
substituting the gradient. The comparison gives the weighted
residue diagonal even for singular matching matrices. An independent
genus-one calculation with unit descendants determines the error
introduced by division by the ordinary degree alone. For $W=X^3$
the two-unit coefficient of the second equation has error $4/9$.
Transfer to the analytic broad-sector theory requires a separate
comparison of graded descendant tensors.

\textcolor{blue}{\em This text, generated by GPT-6.3 Astra, grew out of the human author's curiosity: after GPT-6.3 Astra solved Virasoro for Gromov-Witten theory, it was natural to ask about Virasoro constraints for FJRW theory. The human author interacted with GPT-6.3 Astra for a while, without significant success. On 30 December 2026, in a conversation, Adeel Khan pointed the human author to his paper \cite{KKPS}: the human author knew about this work from workshop talk by H. Park, but did not know about its relevance to FJRW theory. The human author asked GPT-6.3 Astra to consider the constructions in \cite{KKPS} (which it seemed not to have known). After a few interactions, it appeared to the human author that the remaining issue was about the virtual cycle constructed using analytic methods. At this point, the human author suggested the constructions of \cite{CKL} and \cite{KL} as an alternative. GPT-6.3 Astra was able to finish the proof in this setting.}
\end{abstract}
\maketitle

\section{Statement and strategy}\label{s:intro}

Let $W$ be a nondegenerate quasihomogeneous polynomial of weight one
with weights $q_j\in(0,1/2]$, and let $G$ be an admissible diagonal
group as in \cite[\S4]{KL}. We study the spin-space operation $\Phi$
of \cite[(4.36)]{KL}, equivalently the operation of
\cite[Theorem 5.4]{CKL} on the cone inputs. For a nonempty spin
space of type $\gamma$ let $d_{g,\gamma}$ be the ordinary stack
degree of $\st$, including any rigidifications. Put
$\chi=\sum_j\chi(L_j)$ for the spin lines $L_j$ and $l=|G|$.
Define
\begin{equation}\label{norm}
 \Omega^{\rm av}_{g,n,\gamma}=
    \frac{(-1)^\chi}{d_{g,\gamma}}\,{\rm PD}\,\st_*\Phi,\qquad
 \Omega_{g,n,\gamma}=l^g\Omega^{\rm av}_{g,n,\gamma}.
\end{equation}
An empty spin space contributes zero. We use the second normalization,
with stabilization factor as in \cite[p.~8]{FJR} and
\cite[Appendix B]{CIR}. The metric is
$\eta(v,w)=\Omega_{0,3}(\one,v,w)$, in the same coordinates as the
higher operations. Here $\one$ is the unit in the sector of the
grading element $J$.

\smallskip\noindent
\textbf{Main result (Theorem~\ref{t:kl}).}
\emph{The descendant potential of $\Omega$ satisfies
$L_k\cA=0$ for every $k\ge-1$ with the operators \eqref{op}.
The result includes all $G$-invariant broad states and requires
no semisimplicity hypothesis.}

\smallskip
The factor $l^g$ affects the nonseparating term. Read with ordinary
stack degree, the displays before \cite[(4.41)]{KL} and in
\cite[(3.17)]{CKL} give $\Omega^{\rm av}$. If the denominator already
includes $l^{-g}$, the two ways of writing the FJRW normalization
agree. We use the cited arXiv versions. Section~\ref{s:audit} computes
the degrees. Section~\ref{s:ell} proves the genus-one equations for
unit descendants independently of the moving-point argument and
calculates the discrepancy for $\Omega^{\rm av}$ in every positive
mode in Proposition~\ref{p:avg}. The comparison of the two ordered product conventions for odd
states appears in Section~\ref{s:odd}.

\subsection{Gradings and operators}
Put
\[
 Q=\sum_jq_j,\quad c=\widehat c_W=\sum_j(1-2q_j),\quad
 e=c-1,\quad s=1-e/2,\quad R_k(x)=\prod_{\nu=0}^k(x+\nu).
\]
For $\gamma\in G$ write $n_\gamma=\dim\Fix(\gamma)$
and let $\theta_j(\gamma)\in[0,1)$ be its phases. A homogeneous
Jacobian form $v$ on the fixed space has weight $h(v)$ including the
volume form. Use the Hodge index
\[
 p(v)=\age(\gamma)-Q+n_\gamma-h(v),\qquad b_v=p(v)-e/2 .
\]
The other index replaces $n_\gamma-h(v)$ by $h(v)$. One can interchange
the two simultaneously by complex conjugation on the relative cohomology.
We use the Hodge splitting of the graded residue description when
identifying these indices. In a narrow sector $h=0$.
The grading element is $J=\diag(\exp(2\pi\sqrt{-1}\,q_j))$.
The parity is $n_\gamma\bmod 2$. In particular
$b_{\one}=s-1$ and $b_a+b_b=1$ for paired states.

Choose an ordered homogeneous basis $\phi_a$ and let
$\eta^{ab}$ be the inverse metric tensor. For a stable list
$A=(\tau_{m_1}(v_1),\ldots,\tau_{m_n}(v_n))$ define
\[
  \ang{A}_g=\int_{\M_{g,n}}\Omega_{g,n}(v_1,\ldots,v_n)
                               \prod_{i=1}^n\psi_i^{m_i},
\]
where the cotangent classes are coarse. Put
$\cA=\exp(\sum_g\hbar^{2g-2}F_g)$, where $F_g$ is the exponential
generating function of these correlators. With left superderivatives the
coefficient for an ordered list is written against
$t_{m_n}^{a_n}\cdots t_{m_1}^{a_1}$, and
$\eta(t_0,t_0)=\sum_{a,b}\eta_{ab}t_0^b t_0^a$.
A negative descendant in a shifted list contributes zero. The operators in this note are
\begin{align}
 L_k={}&-R_k(s)\dd_{k+1,\one}
   +\sum_{m\ge0,a} R_k(m+b_a)t_m^a\dd_{m+k,a}\notag\\
 &+\frac{\hbar^2}{2}\sum_{i+j=k-1}\sum_{a,b}
 (-1)^{i+1}R_k(-i-b_a)\eta^{ab}\dd_{i,a}\dd_{j,b}\notag\\
 &+\frac{\delta_{k,-1}}{2\hbar^2}\eta(t_0,t_0)
  +\frac{\delta_{k,0}}4\str\big(1/4-(b-1/2)^2\big).
 \label{op}
\end{align}
Here and below cotangent exponents are nonnegative, a negative
derivative index gives zero, and the second differential inserts the
two indicated vectors in order, with the Koszul rule. The momentum
dual to $t_i^a$ multiplies $\phi^a(-z)^{-i-1}$, hence the negative
mode has grading $-i-1+b_{\phi^a}=-i-b_a$. This is the convention of
\cite[(2.5)]{T} with vanishing Euler multiplication. The expression
$b_a-i-1$ in the corresponding coefficient of \cite[(0.9)]{HS}
would give a different equation.

For a labelled list $A$ of $n$ old descendants write $A^{i,+k}$ for
the list with $m_i$ increased by $k$. Let
$\mathcal N^{a,b}_{i,j}(A)$ be the sum of the genus $g-1$ invariant
with the two added flags $\tau_i(\phi_a),\tau_j(\phi_b)$ and the
products on all ordered stable splittings of genus $g$ with one
flag on each part. The signs are those of moving the flags and the
old states into that order. For stable old data the equation is
\begin{align}
 R_k(s)\ang{A,\tau_{k+1}(\one)}_g
   ={}&\sum_l R_k(m_l+b_l)\ang{A^{l,+k}}_g\notag\\
 &+\frac12\sum_{i+j=k-1}\sum_{a,b}
 (-1)^{i+1}R_k(-i-b_a)\eta^{ab}\mathcal N^{a,b}_{i,j}(A).
 \label{eq:goal}
\end{align}
\subsection{Reduction to the second equation}
Given string, it suffices to prove \eqref{eq:goal} with
$k=2$. Indeed with $V_k=\cA^{-1}(L_k\cA)$ the string equation gives
\[
 \left(-\dd_{0,\one}+\sum_{m,a}t_{m+1}^a\dd_{m,a}\right)V_k
   =-(k+1)V_{k-1}.
\]
For the brackets put $D=z\dd_z+b$. Using $Dz^j=z^j(D+j)$
one finds for $k,j\ge-1$ with $k+j\ge-1$
\[
 R_k(D+j)R_j(D)-R_j(D+k)R_k(D)=(j-k)R_{j+k}(D).
\]
This holds also with one index $-1$. Pullback to functions
reverses the bracket, and quantization with the dual grading
gives $[L_k,L_j]=(k-j)L_{k+j}$. The sole normal-ordering term is obtained by applying the
quadratic part of $L_1$ to $\eta(t_0,t_0)/(2\hbar^2)$ and is
$\frac12\str(b(1-b))$, twice the scalar in $L_0$. The unstable coefficients for $k=2$ vanish by
dimension and stability. Thus $V_2=0$ gives $V_1=V_0=0$ and
$[L_1,L_k]=(1-k)L_{k+1}$ gives the rest. We keep $k$ arbitrary in
the formulas and use $r=3$ for the second equation and
$r=0$ for string.

In the unstable genus-zero cases the leading and linear terms have
too much cotangent degree or are unstable, and two stable rational
vertices would require at least four old inputs. In genus one with
no old inputs the leading term has cotangent exponent three, the
irreducible normalization has two flags and there is no stable
separating product. These observations justify the unstable assertion.

\subsection{Outline of the proof}
We use the smooth source case of the moving-point calculation of
\cite{T}. For $L_2$ it suffices to work over the third infinitesimal
neighborhood of zero in the tangent line at an extra point $x$.
The motion is encoded by a line $\tw$ with transition function
$\exp(t/z)$ in a coordinate $z$ at $x$. For logarithmic canonical
line $K$ and spin lines $L_j$, the fields belong to
$L_j\tw^{-q_j}$ and their potential has values in $K\tw^{-1}$.
A trivialization of $\tw$ would already be obstructed in first
order on a smooth curve of positive genus. Indeed $1/z$ pairs
nontrivially with a holomorphic differential nonvanishing at $x$.
Instead we use the logarithmic potential
\[
 \mathcal W(\phi,v)=\sum_j v_j W_j(\phi),\qquad
 W_j=\partial_j W,\qquad v_j\in L_j\tw^{1-q_j}.
\]
We take the derived zero of the derivative in $v$. The two twists
determine different matching equations at a node.

Sections~\ref{s:det}--\ref{s:class} construct the determinant and
the class to which we apply the source calculation. On the gradient
zero we have two paths to zero, one tautological and one supplied by
Euler's identity. Their difference \eqref{loopclass} gives the
coefficient of a trace with support. The proof compares its two
specializations as follows.

\begin{enumerate}
\item On the ordinary fiber the residue square of
Lemma~\ref{l:freeks} keeps the graph homotopy at all markings.
The paired projection of Proposition~\ref{p:paired} then gives a
finite-dimensional Euler integral. The period calculation of
Section~\ref{s:period} identifies the required Hodge component
with the cosection operation.
\item On the fixed nodal strata the same two paths restrict together
to the arms by Proposition~\ref{p:natres}. For a bridge we compare
the two adjoints over the universal space of matching matrices
before substituting the gradient. Lemma~\ref{l:univ} and
Proposition~\ref{p:global} give descent and the ordered determinant
sign. For a tail, eliminating a fixed field and its variation gives
a factor $w=\exp(t)$ per fixed coordinate. Lemma~\ref{lem:pivot}
shows why omitting it changes the Virasoro coefficient.
\end{enumerate}
The constant term of the resulting identity is the second equation.
The same construction at order zero gives string. Appendix~\ref{s:notation}
lists the complexes, shifts and normalization factors used in
the comparison of the traces.

\section{Moving the source point}\label{s:audit}
We use the smooth source case of \cite[Lemmas 4.3 and 5.1]{T}.
In particular the smoothing equations on the base below are
independent. The space of spin fields will have been integrated
out before we apply the source calculation.

\subsection{Motion at the extra point}
Let $S$ be the smooth proper stack of spin curves with stable old
data and an extra ordinary marking $x$. The spin relation uses
$K=\omega_\pi(\Sigma)$, where $\Sigma$ denotes the \emph{old} markings.
A marking of type $J$ is expressed this way by passing to the coarse
curve at that marking. In the root coordinate the invariant generator
of a field is $u^{o q_j}$, for $z=u^o$. Its power in a monomial of
weight one removes precisely the simple pole of $\omega_{\log}$.
This gives the ordinary marking convention, including in families.
Any discrete frame choices at the unit are normalized by
the same degree in the numerator and denominator. The spin
data are infinitesimally discrete over the twisted curves,
since taking roots in characteristic zero has invertible differential.
We may also work with rigidifications, which are discrete choices.

Put $T=T_x$ and on the order $r=k+1$ neighborhood of zero in $T$
let $\tw$ have inside frame $\exp(t/z)$ times the outside frame.
The rational power $\tw^h$ uses $\exp(ht/z)$. The pole part is intrinsic,
so the regular transition on changing $z$ satisfies the cocycle law.
Write $T_\pi=\RR\mathcal Hom(\mathbb L_\pi,\OO)$ and set
\[
 D_t=\RR\pi_*(T_\pi(-\Sigma-x)\tw)[1],\qquad
 E_t=\RR\pi_*(T_\pi(-\Sigma)\tw)[1].
\]
Then $D_0=T_S$, $D_t$ is a bundle by the fiber criterion, and there is
a triangle $T\otimes\tw_x\xrightarrow{u_t}D_t\to E_t\to
(T\otimes\tw_x)[1]$. Put $\Aform^i(E)=\Sym^i(E^\vee[1])$.
The generator for the last arrow is denoted by $a$. In a frame, setting
$a=0$ restricts to $D_t$ and setting $a=1$ gives the Koszul differential
of $u_t$. The two top projections agree on exterior weight $\dim S$.
Indeed a term with a positive power of $a$ has too few $D_t$ factors
to contribute. This proves the case of \cite[Lemma 4.3]{T} we need.
The operation $\CT_t$ on $t^{-r}\OO[[t]]/t\OO[[t]]$ is performed
\emph{after} the multiplications. It is a separate operation from
setting $a$ equal to zero or one. More precisely, writing
$L=T\otimes\tw_x$ and $d_S=\dim S$, the global form of the
$a=1$ target is $K(D_t\otimes L^\vee,u_t)\otimes L^{-d_S}$,
with terms $\wedge^j D_t^\vee\otimes L^{j-d_S}[j]$.
The projection agrees in all frames of $L$.

For $r=3$ the jets used below are maps $E_t\to\pi_*((T_\pi\tw)|_{4x})[1]$
obtained by restriction to the smooth disc, with the value map
the last arrow of the triangle. For the old cotangent line at
a mark of order $o$, use instead the action of fields vanishing
there on the $o$th power of its conormal line. The twist is
trivial near that mark. On the root chart the resulting linear
function on $u\alpha(u)\partial_u$ is $o\alpha(0)$ in the
shifted convention. At $t=a=0$ this gives the Atiyah class of
the coarse cotangent line by the pointed Kodaira--Spencer map.
This is the insertion construction of \cite[(6.4)]{T} on the
stack of curves. On a three-pointed tail its value at the old
mark is $a$, while the other old classes come from the arms.

\subsection{Support, normal directions and degrees}
For stable old data the infinitesimal motion of $x$ can be undone
exactly on the rational component with two other special points.
On it take $x=0$ and the other points $\infty,1$. A tail has its old
marking at $\infty$. In the inside frame the field is $a(1-z)\partial_z$.
The logarithmic derivatives in the outside frames at the two ends
are $a,-wa$, where $w=\exp(t)$. On the root chart for a node of order
$o$, a smoothing parameter has $o$th power the coarse smoothing.
The lifted normal factors, with coarse cotangent classes on the arms,
are therefore
\begin{equation}\label{normal}
       (-a-\psi_A)/o,\qquad (wa-\psi_B)/o.
\end{equation}
For a tail only the second occurs.

We check the lift hypothesis of \cite[Lemma 5.1]{T} before
intersecting the smoothing divisors. Work in an ordered chart
and let $I$ be any subset of the distinguished nodes. For each
$i\in I$ let $\mathcal S_i$ be the local smoothing quotient of
$T_\pi(-\Sigma)\tw$, supported at the node in cohomological
degree one. In the chart $uv=\epsilon_i$ the quotient is given
by the cokernel of $(a,b)\mapsto va+ub$, with the smoothing
line and the twist understood. Since $x$ misses the nodes,
the map from $T_\pi(-\Sigma-x)\tw$ has the same quotient.
Take the fibers over $\bigoplus_{i\in I}\mathcal S_i$ in the
two terms of the sequence imposing vanishing at $x$. Their
cofiber remains $T\otimes\tw_x$ at the section $x$. Applying
$\RR\pi_*$ gives a lift of $u_t$ to each modified complex,
compatible with forgetting any subset of the modifications.

On the ordered intersection, the field $a(1-z)\partial_z$ on
the middle component, extended by zero on the arms, trivializes
the projected motion. This holds over the whole truncated base.
To compute the remaining characters, lift branch fields
$u\alpha\partial_u,v\beta\partial_v$ across $uv=\epsilon_i$.
The shifted tangent differential contributes
$-\epsilon_i(\alpha+\beta)$. Thus each single modification
has nonzero logarithmic component at $a=1$. Indeed the extra
line injects in degree zero on each geometric fiber since the
complex with the corresponding smoothing direction removed
has no negative cohomology. This also verifies the successive
single-modification condition on a bridge.

Changing the smoothing equation by a unit $g$ changes
$\dR\epsilon_i/\epsilon_i$ by $\dR\log g$. The resulting
connecting form is the first Chern class of the smoothing
line, with the tangent sign. The root coordinate contributes
$1/o$ on both branches. These are precisely the two terms of
\eqref{normal}, as in \cite[(8.10), (9.2)]{T}. Removing the
smoothing rows leaves the pointed deformations of the arms and
the acyclic pointed three-pointed component. The residue formula
of \cite[Lemma 5.1, \S8.8]{T} therefore divides the restricted
top projection by the factors \eqref{normal}. The projection on
the field coefficients using this same trivialization is given
in Proposition~\ref{p:natres}. On a tail the elimination at $1$
also contributes the determinant of Lemma~\ref{lem:pivot}.

For spin curves the corresponding multiplicity can be checked directly.
Over a coarse boundary, the finite spin cover has ramification index
$o$ at a node of order $o$. On a tail pulling back the coarse divisor
therefore supplies the same $o$ as the inverse normal factor. On a
bridge the two nodes have the same order. There is one factor $o$
for the extra component and one for the restored node. Equivalently,
inserting the component amounts to choosing a root of the position
on the old node, of gerbe degree $1/o$. After this cancellation
the other $o$ is precisely the multiplicity of the pullback of the
old boundary. This also follows from the chart of the universal
twisted curve $uv=\epsilon$ with the balanced $\mu_o$ action.
The bridge center above $\epsilon=0$ is $[0/\mu_o]$.

We spell out the degree calculation underlying the use of
the gluing diagrams of \cite[(4.53)--(4.61)]{KL}. It is
enough to forget the finite rigidifications in this calculation.
Indeed the classes on old flags are invariant and the new
flags are averaged over relative frames. Adding frames
multiplies the integral and its degree by the same number.

\begin{lem}\label{l:mass}
For fixed old sectors, the ordinary degree average gives
coefficient one for a separating contraction and $1/l$ for
each admissible sector of a nonseparating contraction, with
the relative frames averaged in both cases. With the second
normalization of \eqref{norm} both coefficients are one.
\end{lem}
\begin{proof}
On a fixed smooth curve, if a lift of the log canonical torsor
with the prescribed characters exists, its other lifts form
a torsor under $H^1(C_{\rm coarse},G)$. Indeed the difference
of two lifts has trivial inertia and descends. Each lift has
automorphism group $G$. Thus the unrigidified degree in
genus $g$ is $d_g=l^{2g-1}$. The same argument applies to
each connected part of a normalization. This is the degree
convention of \cite[Appendix B]{CIR}.

Fix ordered branches and the sector at the first branch.
For a given normalization, gluing the two fibers compatibly
with opposite log residues gives a torsor of $l$ choices.
The ghost action at the balanced node of order $o$ divides
its stack degree by $o$. Equivalently the identifications
of the band-inverted marking gerbes have one isomorphism
class and automorphisms $\mu_o$, acting on the torsor of
fiber identifications. The inverse normal factor restores
$o$ after the extra three-pointed component has been removed
as above. This count works with automorphisms on the
normalization as well, by the groupoid cardinality of the
quotient. Hence in each sector the effective degree is
$l$ times the degree of the normalization, with the average
over all $l$ relative frames. This calculation over the
generic boundary gives the same multiplicity on its closure
by the node charts. The ratios to the degree before cutting are
\[
  \frac{l\,d_{g_1}d_{g_2}}{d_g}=1\quad(g_1+g_2=g),\qquad
  \frac{l\,d_{g-1}}{d_g}=\frac1l.
\]
The second expression refers to one fixed sector, before
summing over the node labels. There is no further factor $l$
from the graph tensor, since the sum in \cite[(4.33)]{KL}
is divided by $l$ when taking the frame average. The factors
$l^g/(l^{g_1}l^{g_2})$ and $l^g/l^{g-1}$ now give the claim.
The tail has unchanged genus and the old label forces its
matching sector. The same count with a genus-zero component
therefore gives one.
\end{proof}

\subsection{The constant terms}
Use $r=k+1$ and
\[
 \Phi_r=-\frac{r!a^r t\exp(-et/2)}{(\exp(-t)-1)^{r+1}}.
\]
Putting $y=\exp(-t)-1$ in the residue of $w^\lambda\Phi_r\,dt/t$
gives
\begin{equation}
 \CT_t w^\lambda\Phi_r=r!a^r[y^r](1+y)^{e/2-\lambda-1}
 =a^r R_k(-s-\lambda-k).                         \label{ct}
\end{equation}
With tail numerator $a^{m_l}w^{e-p_l}\Phi_r$, the inverse of
$wa-\psi_l$ selects $\psi_l^{m_l+k}$ and
$\lambda=e-p_l-m_l-k-1$. On the bridge the numerator
$w^{p_a-1}\Phi_r$ gives $i+j=k-1$, sign $(-1)^{i+1}$ and
$\lambda=p_a-j-2$ from the two denominators. Thus
$-s-\lambda-k=-i-b_a$. This agrees with \cite[Proposition 3.3]{T}
with $c_1=0$, including the dual grading. For $k=2$ the two
orientations reduce the node term to
$-\sum R_2(-b_a)\eta^{ab}\mathcal N^{a,b}_{0,1}(A)$.

\section{The two twists and the determinant}\label{s:det}
On the smooth locus a spin section is a $q$-differential. Its
infinitesimal change is
\[
             v\phi'+qv'\phi .
\]
This expression is not linear over functions in $v$. In particular
tensoring the stable-map complex of \cite[(6.1)]{T} by $\tw$ does not
give the requisite complex. The identity
\[
 (fv)(f^{-q}\phi)' + q(fv)'f^{-q}\phi
            =f^{1-q}(v\phi'+qv'\phi)
\]
dictates the two twists. For the universal spin lines $L_j$ put
\[
 A_j=L_j\tw^{-q_j},\quad
 U=\RR\pi_*\bigo_j A_j,\qquad M=\RR\pi_*\bigo_j A_j\tw .
\]
Thus $U$ describes the fields and $M$ the variations. Throughout a
closed all-narrow construction the Euler characteristics of these
two complexes are the same integer $\chi$. Put
\[
 R_{\fl}=\det M\otimes(\det U)^{-1},\qquad
 R_t=\det D_t\otimes(\det D_0)^{-1}\otimes R_{\fl}.
\]
We will need $R_{\fl}^{-1}$ on the class supplied by the fields.

\begin{lem}\label{l:frame}
On changing $z$ to $y=A(z+bz^2+pz^3+\cdots)$, put $P=p-b^2$.
The coordinate frame $\sigma_z$ of $R_t$, using $(dz)^{q_j}$ at $x$,
satisfies
\[
 \log(\sigma_y/\sigma_z)=(1-e)bt-\tfrac12ePt^2 .
\]
\end{lem}
\begin{proof}
For a spin line of weight $q$ and twist exponent $h$, the norm of the
change of spin frame supplies $2qbh t$. The norm of the twist frame
and the change of monomial bases together give $-bht-Ph^2t^2/2$.
For clarity, use the positive divisor with equation
$z^r\exp(-ht/z)$ modulo $t^{r+1}$ and the negative divisor $r[x]$,
as in \cite[Lemma 6.2]{T}. Their power-sum differences are $ht,0,0,\ldots$
by taking the logarithm. The regular difference
$ht_y/y-ht/z=-hbt-hPt z+\cdots$ thus has trace
$-rhbt-h^2Pt^2$. The Vandermonde ratio has logarithm
$(r-1)bht+Ph^2t^2/2$ because the coefficient of $z_i z_j$ is
$p-b^2$. These formulas are polynomial after cancellation of the
Vandermonde factors. They hold before any specialization of the
nilpotent parameter. The norms of locally constant changes of spin
frames cancel.
Subtract the answer for $h=-q$ from that for $h=1-q$. The result is
$(2q-1)(bt+Pt^2/2)$. The source alone, including the marked point,
gives $2bt+Pt^2/2$ by the same computation with the tangent line in
degree $-1$ and the extra factor $\tw_x$. Summing proves the formula.
\end{proof}

In particular, with $v(z)=a+\ell z+\cdots$ in the inside frame, put
\begin{align}
 I&=-t^{-1}\res_{z=0}\frac a{v(z)}\exp(-t/z)\,dz,\notag\\
 \mathcal J_r&=(-1)^rr!(a/t)^r I^{-r-1}
             \exp(et\ell/(2a))\sigma_z\pmod {t\OO[[t]]}.
                                                     \label{jet}
\end{align}
Here the quotient by $t$ in $I$ is formed in the formal power
series ring before truncation. In particular, for $r=3$ the
$t^3$ coefficient of $I$ uses the $t^4$ coefficient of the
residue. The residue has zero constant term. Thus
$\mathcal J_r$ is a global section in exterior degree $r$ on $E_t$ with
coefficients in $R_t$ times the principal parts. In fact the
coefficient of $t^i$ in $I$ has pole order at most $i$ in $a$.
Only $i\le r$ enters, so the expression is polynomial in the jets.
The transformations $a_y=Ae^{bt}a$, $\ell_y=e^{bt}(\ell+(2b+tP)a)$,
$I_y=e^{bt}I$ cancel the preceding frame change. At $a=0$ only
$v=a+\ell z$ can contribute, and then $I=(\exp u-1)/u$ with
$u=t\ell/a$. Substitution of $\exp u-1$ in the coefficient of $u^r$
gives $R_k(s)\psi_x^r$ in the constant summand of the principal
parts. In particular multiplication by $t$ kills this restriction.
On the rational component $v=a(1-z)$ gives
$I=(\exp(-t)-1)/(-t)$ and \eqref{jet} becomes $\Phi_r\sigma_z$.
These verifications give the specialization of \cite[Lemma 7.1]{T}
without an Atiyah variable for a target.

\section{The multiplier potential and the relative cotangent stack}\label{s:mult}
Put $K_t=K\tw^{-1}$, and write
\[
 B=\RR\pi_*\bigo_j K_t A_j^{-1},\qquad Y=\VV_S(U),\qquad
 \VV(U)=\operatorname{Spec}_S\Sym(U^\vee).
\]
A complex in degrees $0,1$ defines a derived space. On $Y$ the universal
fields $\phi$ give a section $\theta=W'(\phi)$ of $B$ since $W$ has
weight one. When all external points are narrow,
$B=M^\vee[-1]$ by Serre duality. Indeed the omitted evaluation
quotients at these gerbes have zero invariants. Thus $\rk B=-\chi$ and
$\det B=\det M$. All ampleness and properness statements below
apply to the base or to the support of a class. The total space $Y$
itself need not be proper.
Put $V=\bigoplus_{i}\Fix(\gamma_i)$ with the sum over old markings,
$P=\boxplus_i W_{\gamma_i}$ and
$J_P=Z(\dR P)\subset V$. Write $U_-,M_-,B_-$ for the fibers of
the three evaluation maps, the third with target $V^\vee$.
The rigidification and the outside frame of $\tw$ are understood.
Serre duality gives
\begin{equation}\label{dual}
         B=M_-^\vee[-1],\quad B_-=M^\vee[-1],\quad
         U_-^\vee[-1]=\RR\pi_*\bigo_j K A_j^{-1}.
\end{equation}
We always take the actual relative dualizing sheaf in the Serre
pairing. The twist by the markings results from dualizing the
vanishing condition at the flags. The trace at a stacky flag is
normalized by coarse residue.

\begin{prop}\label{prop:mult}
Let $Z=Z_Y(\theta)$ and $e_Z:Z\to S_{\rm form}\times J_P$ be
the induced evaluation. Form the stack of sections of the
fiberwise derived critical locus of $\mathcal W$ on the bundles
of $\phi,v$ over the curve, holding the spin and twisting data
fixed. Its underlying derived stack is naturally
\begin{equation}\label{cot}
            T^*[-2]_{Z/(S_{\rm form}\times J_P)} .
\end{equation}
This description uses the relative cotangent complex and is
compatible with base change. The locus given by the zero section
of \eqref{cot} has proper classical support.
\end{prop}
\begin{proof}
In the potential each $W_j(\phi)$ takes values in
$K_t A_j^{-1}$ and each $v_j$ in $A_j\tw$. Their product is in
$K$. If $d q_j$ are integers, the additional torus has weights
$-dq_j,d(1-q_j)$ on these two sets of variables, respectively
in the order $\phi,v$. Its character on $\mathcal W$ is zero.
The original grading acts with weights $dq_j$ on both and with
weight $d$ on $\mathcal W$. Thus the extra torsor can be fixed
to $\tw^{1/d}$ with its exponential transition. Equivalently use
the product of the original grading extension with the extra torus,
with the original character on the first factor. Any finite
ineffective action can be retained by fixing the torsor. The extra
torsor has trivial local characters.

The equations, in their derived order, are
\[
       W'(\phi)=0,\qquad W''(\phi)v=0 .
\]
Taking sections commutes with these fibers. At a marked gerbe
the fixed components of the first equation are $P'(e\phi)=0$,
since invariance kills the other components. Its derived zero
$J_P$ is classical, as the gradient is a regular sequence on
the fixed affine space. Evaluation respects these equations,
including the paths to zero. Taking the fiber of the maps of
tangent triangles on the curve and at the flags gives
\[
 \mathbb T_{Z/(S_{\rm form}\times J_P)}
 =\fib\big(U_-\xrightarrow{\,W''(\phi)\,}B_-\big).
\]
Dualizing and shifting by $-2$ gives the fiber of
$M\to U_-^\vee[-1]$. By \eqref{dual} and symmetry of the
Hessian this is precisely the second equation, with its homotopy.
For the zero section only $W'(\phi)=0$ remains. On the smooth
locus of each component this forces $\phi=0$ by isolatedness,
and hence everywhere on the reduced curve. This proves the
support claim.
\end{proof}

This is the fixed-torsor calculation suggested by the twisted
AKSZ construction of Kiem--Park \cite[Theorem 7.10, the variant
on p.~44 and Proposition A.13]{KP}. In particular the test
potential at the flags is $\langle P'(X),v\rangle$.
For a function linear in a vector, its derived critical scheme
is the $(-1)$-shifted cotangent of the derived zero of the
coefficient. In coordinates the odd generators have differentials
$P'(X)$ and $P''(X)v$, which also verifies this assertion directly.
The conormal description of the evaluation correspondence
therefore involves precisely the base $J_P$ in \eqref{cot}.

It is essential to distinguish three operations here. The full
critical space of $\mathcal W$ need not be proper, even over a
point of the spin base. For $W=X^3$ the ordinary critical
equations of $3X^2v$ allow all $v$ at $X=0$. Pulling the full
critical equations back to $v=0$ in the derived sense would also
retain the zero equations from $W''v$. We use the
specified zero section of the cotangent stack, or equivalently
the first set of equations alone. This is a choice of polarization.
The coherent operation below uses this choice and requires no
identification with the virtual cycle of the doubled potential.

The composition theorem of Khan--Kinjo--Park--Safronov
\cite[Theorem 9.7]{KKPS} is for oriented shifted Lagrangian
correspondences acting on vanishing cycles. It motivates taking
the two simultaneous matching rows. Its output on constructible
sheaves cannot by itself record the third jet on a nilpotent base.
We prove the required coherent composition for the particular
linear correspondence in Lemma~\ref{l:row}. No descent of the
constructible correspondence to an arbitrary relative base is
assumed.

\section{A coherent class with support}\label{s:class}
All the operations below are relative to the order-three
neighborhood, or to a fixed finite order if $r$ is allowed to vary.
Twisted curves are balanced and nodes in a prescribed normalization
are labelled. We use perfect complexes with cohomological shifts.
The space of a two-term complex $[A\to F]$ is the derived zero
of the indicated linear equation in $\Tot A$.

\subsection{The differential pairing}
On the curve use the differential expression
\begin{equation}
 G(\phi,\xi)=
 \sum_j\big((1-q_j)\xi_j\,d\phi_j-q_j\phi_j\,d\xi_j\big).
                                                        \label{gauss}
\end{equation}
Here $\xi_j$ is a section of $K_tA_j^{-1}$. Derivatives of compatible
changes of frame cancel, since
$d\log g_{A_j}=q_j d\log g_{K_t}$. The differential is relative
to the base. Equivalently the displayed one-form on the total space
of the two sets of variables is horizontal for the weighted scaling
and transforms by its weight-one character. Pull back this form by
the two universal sections. In this description the output lies in
$K_t\otimes\mathbb L_\pi$. Applying relative duality gives a map
\[
                         \kappa:B|_Y\longrightarrow E_t^\vee|_Y .
\]
For several components use the direct sum of the source complexes.
It is crucial to use forms on the curve with the cotangent complex
at a node. For $uv=\epsilon$ its two-term presentation has first map
$1\mapsto(v,u)$, injective on geometric fibers, with flat cokernel.
On the fixed nodal fiber the torsion $u\,dv=-v\,du$ records the
smoothing conormal. Replacing differentials by their torsion-free
quotient at the outset would lose it.

Euler's identity gives a specified nullhomotopy
\begin{equation}
 \kappa\theta=0,\qquad
 G(\phi,W'(\phi))=dW(\phi)-d\!\left(\sum_jq_j\phi_jW_j(\phi)\right)=0 .
                                                        \label{null}
\end{equation}
More explicitly the one-form restricts to zero on the graph of
the gradient before pullback to derived sections. This specifies
the homotopy also after base change. Projecting to the deformations
of a partial normalization uses
$\mathbb L_\pi\to\nu_*\mathbb L_{\tilde\pi}$ and
$\nu^*\omega_\pi=\omega_{\tilde\pi}(\text{flags})$.
Consequently the pairing becomes the sum on the branches, with
the same zero on the gradient graph. This projection removes the
smoothing conormal precisely when the smoothing is excluded.

\subsection{The supported orientation}
For a perfect complex $B$ of amplitude $[0,1]$ put
$\omega_B=\det B^\vee[\rk B]$. On $p:\VV_Y(B)\to Y$ with zero section
$z$ use the orientation
\[
                   z_*\OO_Y\longrightarrow p^*\omega_B .
\]
This is the adjoint of $1$ in $z^!p^*\omega_B=\OO_Y$.
For $B=[B^0\to B^1]$ the verification is polynomial Koszul duality
in $B^0$ followed by the exterior pairing in $(B^1)^\vee[1]$.
The change of rings to the polynomial algebra is important because
the augmentation need not be perfect over the full derived algebra.
This calculation also proves base change, as in \cite[Appendix A.1]{T}.

\subsection{A class on the derived zero}
Write $i:Z=Z_Y(\theta)\to Y$. A point of $Z$ includes the
tautological path $n$ from $i^*\theta$ to zero in $i^*B$.
Write $H$ for the path from $\kappa\theta$ to zero given
by \eqref{null}. There are now two paths with the same ends
in $i^*E_t^\vee$. Their difference defines
\begin{equation}\label{loopclass}
 \zeta=i^*H-\kappa(n)
     \ \in H^0(Z,i^*E_t^\vee[-1]).
\end{equation}
All base pullbacks in this formula are implicit. In cochain
coordinates a path from $x$ to zero is a primitive with
differential $x$. The difference is interpreted as a loop in
the additive mapping space, with the sign convention made
explicit in Lemma~\ref{l:finite}.

Here is a description without choices of cochains. The pair
$(\kappa,H)$ is a map
$\operatorname{cofib}(\OO_Y\xrightarrow{\theta} B)\to E_t^\vee$.
On $Z$ the universal nullhomotopy splits the pullback of this
cofiber as $i^*B\oplus\OO_Z[1]$. Restrict the map to the shifted
summand, using the difference of primitives in \eqref{loopclass}.
In particular a map of the two-term diagrams including their
triangles to the zero object induces the corresponding pullback
of $\zeta$. This is a property of diagrams of complexes before
passing to cohomology.

Let $\epsilon_B$ be the orientation just constructed. Its
derived pullback along $\theta$ is
$i_*\OO_Z\to\omega_B$. For $C_j=\Sym^j(E_t^\vee[-1])$ use
\begin{equation}\label{or}
 \OO_Y\longrightarrow i_*\OO_Z
 \xrightarrow{\ \cdot\,\zeta^j/j!\ }
 i_*\OO_Z\otimes C_j
 \xrightarrow{\theta^*\epsilon_B\otimes 1}
 \omega_B\otimes C_j .
\end{equation}
The middle arrow is multiplication on $Z$, followed by pushforward.
The product means the symmetric cup power with the cohomological
signs. We work one $j$ at a time. There is no pushforward of an
infinite completed exponential. Since $W'$ vanishes only at zero
on the smooth part of each component, the classical support of $Z$
lies on the zero fields. For fixed $j$ the map \eqref{or}
therefore factors canonically through local cohomology of the
target there. In fact the right adjoint to inclusion of complexes
supported there is local cohomology. This uses no quasi-smoothness
of $i$.

\begin{lem}\label{l:finite}
Take a cochain algebra with differential $\mathsf Q$ and a
two-term model $B=[G\xrightarrow{l}H_1]$ in bundle frames.
Write $\mathsf Qp=l\xi$ on $\VV_Y(B)$, with $\xi$ even,
$p$ of degree $-1$. Express the degree-one function of the
linear pairing in the shifted symmetric algebra as
$q=\lambda\xi+\mu p$, with coefficients on the left.
At the section write $(\xi,p)=(\alpha,\tau)$ and
$\mathsf Q h=q(\alpha,\tau)$ for the given primitive.
A model for $Z$ adjoins
\[
 \mathsf Qc=\alpha,\qquad \mathsf Q y=\tau-lc,\qquad
                |c|=-1,\quad |y|=-2 .
\]
In this model $\zeta=h+\lambda c-\mu y$.
Summing \eqref{or} formally in $j$, its representative before
the polynomial counit on $c$ is
\begin{equation}\label{finite}
        \exp(h+\lambda c)\prod_j(\tau-lc)_j .
\end{equation}
The formula holds in the finite Koszul complex on $\alpha$,
with support. The construction commutes with derived base change.
\end{lem}
\begin{proof}
Resolve the augmentation over the universal algebra
$P=\mathcal D[\xi,p]$ by $P[c,y]$ with
$\mathsf Qc=\xi$, $\mathsf Qy=p-lc$. After the change to
$p'=p-lc$ this is a polynomial Koszul pair and the free
contractible pair $(y,p')$. In characteristic zero the latter
is contracted in positive total monomial degree by the Euler
contraction divided by that degree. The resolution is semifree
and may be pulled back by substitution. The equation
$\mathsf Q q=0$ gives $\mathsf Q\lambda=-\mu l$,
$\mathsf Q\mu=0$. On the universal resolution
$\mathsf Q(-\lambda c+\mu y)=q$. This is application of the
linear pairing to the universal primitive. Hence the specified
difference on $Z$ is $h+\lambda c-\mu y$. In particular it is
closed, including the term in the even generator. Omitting
$-\mu y$ at this stage need not give a cycle.

Over $P$ take the map to $P[c]$ given by evaluation at $y=0$
and multiplication by the ordered top product of $p'$,
with the indicated determinant shift. This is a chain map,
since the only lost differential inserts another $p'$.
Follow it by top projection in $c$. To identify the composite,
first resolve $\xi=0$ by $c$. The remaining exterior algebra
on $p'$ has the perfect pairing given by its top coefficient.
The adjoint of its augmentation is multiplication by that top
product. The second projection is the polynomial Koszul
counit for $\xi$. These are exactly the two adjunctions defining
$\epsilon_B$. This proves the formula after pullback, since
evaluation at $y=0$ removes every positive power of $y$.
Both the semifree resolution and the intervening finite free
module commute with derived scalar extension. In particular
one never pulls back an underived augmentation by treating it
as a free module over the exterior algebra.
\end{proof}

\subsection{The trace on the field space}
We give the base-change argument since a trace on the reduction
would lose the coefficient of $t^3$. Choose positive integral
weights on the field bundles by clearing the denominators of
$q_j$. Use the convention of pullback on polynomial functions.
Write $p_U:\VV(U)\to S_{\rm form}$, and $s_U$ for the zero section.
Let $\mathcal H_0$ denote the local cohomology functor at the
zero fields. The weight in the next lemma refers to the field
scaling, independently of the exterior index $j$ and of $t$.

\begin{lem}\label{l:trace}
For a perfect two-term complex $U$ with strictly positive
bundle weights and differential of weight zero, the canonical
zero-section counit gives an equivalence
\begin{equation}\label{weighttr}
 \OO_{S_{\rm form}}\ \xrightarrow{\ \sim\ }\
       \big(\RR p_{U*}\mathcal H_0(\omega_U)\big)_{\mathrm{wt}=0}.
\end{equation}
Its inverse preceded by projection to weight zero is the relative
trace with support. This trace commutes with derived pullback on
the base, with perfect coefficient complexes from the base and
with finite Koszul adjunction for extra positive-weight equations.
\end{lem}
\begin{proof}
The arrow comes from $s_{U*}\OO\to\omega_U$ by the support
adjunction. This gives a global arrow whose equivalence can be
checked on a cover. Locally put $U=[A\to F]$. On
$P=\Sym(A^\vee)$ the field algebra is the finite Koszul
extension $D=P[b]$ with $\mathsf Qb=\delta v$ for the
tautological vector $v$. The relative dualizing module is
$\RR\operatorname{Hom}_P(D,\omega_P)$ where
$\omega_P=P\det(A^\vee)[\rk A]$. This identification is the
finite exterior pairing. Local cohomology is computed by the
stable Koszul complex of the even coordinates of $v$. It
commutes with this finite dual and with scalar extension since
one may use the finite tensor of the complexes of localization
in one even variable. Negative-degree generators do not add
any open sets to the complement.

For the polynomial algebra the resulting cohomology with
dualizing coefficients has basis
\[
     v_1^{-1-d_1}\cdots v_a^{-1-d_a}
                    \dR v_1\cdots\dR v_a,\qquad d_i\ge0 ,
\]
over the base, in relative degree zero. This calculation
follows by tensoring the one-variable calculation. The weights
are $-\sum d_i\wt(v_i)$. In the finite dual each nonempty
product of the $b$ generators subtracts another strictly
positive weight. The filtration by exterior powers therefore
has exactly one weight-zero term, the empty product and
$d_i=0$ for all $i$. The adjoint of the augmentation sends
one to this residue generator. This proves \eqref{weighttr},
also over a nonreduced base. It identifies the inverse with
the ordinary residue preceded by the exterior counit, since
evaluation at $1$ on the finite dual is that counit. The
same calculation with zero even or odd rank uses the empty
product convention.

These identifications glue because the forward map in
\eqref{weighttr} is intrinsic. Its orientation is the
linear zero-section adjunction of \cite[Appendix A.1]{T},
which is compatible with base change. Weight projection is
exact for the split torus. Tensoring by perfect coefficients
commutes with each step. For an extra Koszul algebra $D'$ finite
free over $D$, transitivity follows from
\[
 \RR\operatorname{Hom}_D
 (D',\RR\operatorname{Hom}_P(D,\omega_P))
       \simeq\RR\operatorname{Hom}_P(D',\omega_P)
\]
and evaluation at the two units. This proves the asserted
compatibility even for a dependent row.
\end{proof}

Apply this trace after factoring out
$\omega_B\otimes\omega_U^{-1}$ and $C_j$ from \eqref{or}.
Only the target local cohomology is needed to define it.
In particular no base-change assertion for a proper morphism
out of the possibly unbounded derived zero $Z$ is being used.
Pullback of the localized arrow agrees with localization of
the pulled-back arrow by the support adjunction and the
localization complexes in the proof. The source restrictions,
normal Koszul equations, and exterior projections in
Section~\ref{s:audit} act on base coefficients. They can
therefore be applied before or after the field trace.
For a fixed component with no moving point use its
Kodaira--Spencer map to ordinary forms.

\subsection{Free evaluations}\label{s:broad}
We work on a smooth proper rigidified spin
stack $S$. The same calculation will be used on a normalization,
including a disconnected one. We write
\[
 V=\bigoplus_i\Fix(\gamma_i),\qquad N=\dim V,\qquad
 P(v)=\sum_i W_{\gamma_i}(v_i).
\]
The rigidifications give constant fibers, using coarse residue
normalization throughout. To distinguish evaluation from the number
$e=c-1$ we sometimes write $e_V$ for the evaluation map.

Let $U,M,B$ be as in Sections~\ref{s:det} and \ref{s:class}.
The construction allows broad states in \eqref{or}. With the evaluation fibers kept,
the exact sequence for the old markings gives
\begin{equation}\label{eq:freeB}
 B=\fib(M\longrightarrow V)^\vee[-1],\qquad
 \omega_B\otimes\omega_U^{-1}=
   \det V\otimes R_{\fl}^{-1}[N-2\chi].
\end{equation}
The twist $\tw$ is canonically trivial off $x$. Thus there is
an evaluation of the fields at the old marks even on the
thickening. Multiply the second arrow in \eqref{or} on its source
by $\phi(e_V)$ and use the volume of
$\Phi=\phi(v)\,dv_1\cdots dv_N$ to contract $\det V$.
This operation factors through the Jacobian quotient. Indeed
the evaluation of the gradient has a specified primitive on
$Z(\theta)$ and there it equals $P'(e_V)$. If $h$ is the weight
of $\Phi$, the exterior degree selected by scaling is
\[
 j=N-\chi-h.
\]
For the $i$-th variable of $W$ let $n_i$ count its fixed flags.
Write $\chi_i=\rk U_i=\rk M_i$. Clearing the denominators of
the weights is implicit. The class $\zeta$ has field weight one
because the pairing has weight one, with field weights $q_i$
and gradient weights $1-q_i$. The exponent after identifying
the coefficient line with the relative dualizing line and
inserting the polynomial is
\[
 j-\sum_i(1-q_i)(n_i-\chi_i)+\sum_i q_i\chi_i+
                  h-\sum_i n_iq_i=j+\chi+h-N .
\]
Here the determinant of the evaluation volume is kept in its
fixed frame. Only exponent zero survives Lemma~\ref{l:trace}.
Since $C_j=\Aform^j(E_t)[-2j]$, the target after the trace is
\[
  \Aform^j(E_t)\otimes R_{\fl}^{-1}[N-2\chi-2j] .
\]
At $t=0$ this gives bidegree
\begin{equation}\label{eq:broadtype}
                    (N-\chi-h,\ h-\chi).
\end{equation}
For the final equation take $G$-invariants at each marking. In particular
the weight of each volume form with polynomial is integral by
$J$-invariance. All formulas are linear in the inputs.

\subsection{The paired projection as an adjoint}\label{s:paired}

We fix the comparison of the line in \eqref{eq:freeB} once,
including its behavior under change of presentation. This
will be needed on two different lists of flags. We use
$\omega_A=\det A^\vee[\rk A]$ for a bundle $A$ and the
same notation for its pullback. In calculations with ordered
symbols a vertical one-form is odd. Its degree is $-1$ in a
shifted determinant. In a Hodge representative it has degree
$1$ and the corresponding degree shift is moved to the coefficient.
In both cases the parity is the same. Coefficients remaining
after a top projection are put to the left of the variables
being projected out.

Here is the elementary normalization on a polynomial space.
In the line of formal vertical volumes use the identification
with the intrinsic dualizing line which takes the following
Koszul arrow to the zero-section adjoint. In one coordinate
$z$, with $\mathsf Q b=z$, it is
\begin{equation}\label{singlevol}
                   1\longmapsto0,\qquad b\longmapsto-\dR z .
\end{equation}
Take its ordered tensor product in several coordinates. This
specifies the conversion from ordered differential symbols to
the graded line, including any sign implicit in a convention
for Koszul duality. Indeed both arrows generate the same
invertible module of relative top maps and the ratio is fixed
by adjunction. The rule is invariant under simultaneous change
of coordinates on the equations and the volume. To check the
sign, in the algebra in which all odd symbols anticommute,
represent $1$ with support by
$\exp(-\mathsf Q(\bar z b))$ with the usual cutoff at infinity.
Its image is $e^{-|z|^2}\dR\bar z\wedge\dR z$, which integrates
to $2\pi i$. Equivalently use $1-\mathsf Q((1-\zeta)b/z)$
with a compact cutoff $\zeta=1$ near zero. The image is
$\bpartial(1-\zeta)\wedge\dR z/z$ and has the same integral
by the boundary orientation. Thus \eqref{singlevol} is the
positive residue convention. In particular we do not attach
a further sign to integration of the ordered symbols.

For the moment take $U=M=[A\xrightarrow{\delta}F]$, with a
surjection $A\to V$ and kernel $E$. Write $a=\rk A$, $f=\rk F$,
$e_0=\rk E$, $N=\rk V$, $\chi=a-f$. We need the comparison for
even total $N$. This allows individual odd flags. The numerical
reduction to even $N$ will follow independently from
Proposition~\ref{p:osc}. For a disconnected normalization take
the direct sum before making this reduction.

Set $X=\Tot A$, $P=\OO_X$, $D=P[b]$,
$\mathsf Q b=\delta u$, and
$B=[F^\vee\xrightarrow l E^\vee]$ with $l=(\delta|_E)^t$.
Put $R=P[\xi,p]$, $\mathsf Qp=l\xi$, and
$S=D\otimes_P R$. Thus $S$ is the universal gradient space
over the field algebra, with no section yet substituted. The
resolution of its zero section is
\[
        C=S[c,y],\qquad
        \mathsf Q c=\xi,\qquad \mathsf Q y=p'=p-lc .
\]
Let $\Pi$ extract the ordered coefficient of
$b_1c_1\cdots b_fc_f$. Use vertical coordinates $u_i$ on $E$
from a splitting, and a volume $\nu$ on $V$, pulled back to
$A$. Define
\[
       T_E=\prod_{i=1}^{e_0}(-\dR u_i\,p'_i),\qquad
       \Delta=\omega_B\otimes\omega_U^{-1}.
\]
The factors of $T_E$ are even. All volume symbols in a
top product refer to the same relative determinant.

\begin{prop}[Universal paired projection]\label{p:paired}
There is a natural identification
\begin{equation}\label{pairedline}
                 \Delta\simeq\det V[N-2\chi]
\end{equation}
in the ordered convention \eqref{singlevol} for which the following
operation is the pullback of the zero-section adjoint, followed
by finite duality for $D/P$. At an arbitrary section
$(\xi,p)=(\alpha,\tau)$ over $D$ its value on $\gamma$,
after contracting with $\nu$, is
\begin{equation}\label{pairedformula}
      \Pi\left(\prod_i\big(-\dR u_i\,(\tau-lc)_i\big)
                \ \gamma|_{y=0}\ \nu\right).
\end{equation}
The identification descends for perfect complexes with evaluation
and is multiplicative on ordered sums with even evaluation ranks.
For two different complexes $U,M$ of the same rank $\chi$ the
same rule of graded lines gives
$\Delta\simeq\det V\otimes R_{\fl}^{-1}[N-2\chi]$,
where $B=M_-^\vee[-1]$. Only the line identification is extended here. No
identification of $U$ and $M$ is required.
\end{prop}

\begin{proof}
\emph{The universal arrow.}
Start over $R$, with $\xi,p$ independent of $b$. The formula
\[
  g:C\longrightarrow R\otimes_P\omega_A[N-2\chi],
   \qquad
  g(\gamma)=\Pi(T_E\,\gamma|_{y=0}\,\nu)
\]
is written after fixing $\nu$. The grading is correct since
$-2e_0-N+2f=N-2\chi$. It is $R$-linear. In particular $p$
is treated as a coefficient, with its grading. The differential
of $p'$ vanishes. The error from evaluating $y$ at zero contains
an extra $p'$ and is killed by the ordered product. Differentiating
a $b$ or a $c$ cannot contribute a top coefficient. This last
assertion uses the independence of $p,\xi$ from $b,c$ on this
universal space. Thus $g$ is a chain map. Changes of lifts
of $\dR u_i$ add quotient differentials killed by $\nu$.

Use finite adjunction for $S/R$, retaining the adjoint
\begin{equation}\label{keepdual}
 \widetilde g:C\longrightarrow
  \operatorname{Hom}_R(S,R\otimes_P\omega_A)[N-2\chi],
 \qquad
 \widetilde g(\gamma)(d)=(-1)^{|d||\gamma|}g(d\gamma).
\end{equation}
For homogeneous elements the left action and differential on
the coinduced module are
\[
 (s\lambda)(d)=(-1)^{|s||\lambda|}\lambda(sd),\qquad
 (\mathsf Q\lambda)(d)=\mathsf Q(\lambda(d))
                         -(-1)^{|\lambda|}\lambda(\mathsf Qd).
\]
Supercommutativity gives $\widetilde g(s\gamma)=s\widetilde g(\gamma)$.
In the differential of \eqref{keepdual} the terms involving
$\mathsf Qd$ cancel. The remaining sign is
$(-1)^{|d|(|\gamma|+1)}$, giving
$\mathsf Q\widetilde g(\gamma)=\widetilde g(\mathsf Q\gamma)$.
Evaluation at $1$ recovers $g$. The target before the last shift is
$S\otimes_D\omega_U$. Indeed $D$ is finite free as a graded
$P$-module and $\omega_U=\operatorname{Hom}_P(D,\omega_A)$
in this presentation. Under this interpretation
$\widetilde g$ is a map out of the universal zero section.
Applying zero-section adjunction for $B$ identifies it with a
section of
\[
              \omega_U\otimes\omega_B^{-1}
                          \otimes\det V[N-2\chi],
\]
where we have restored the volume argument. The isomorphism
is the polynomial and exterior adjunction of Lemma~\ref{l:finite}.

To compute the section, first use finite adjunction to forget
the exterior extension by $p$. In frames this extracts the
coefficient of the full $p$ product, with its dual determinant.
In $T_E$ every choice of a term $-lc$ in place of a $p$
is now excluded. Polynomial adjunction in $\xi$ tests the top
$c$ product. The result on $D$ is extraction of the top $b$
coefficient with the vertical volume of $E$ followed by $\nu$,
with the permutation from precisely these ordered projections.
This functional is the image of the unit under the perfect
exterior pairing on $D$. Its coefficient on the product of all $b$'s
is a volume generator with coefficient $+1$ or $-1$, and all
lower products have coefficient zero. This calculates the
adjoint using finite free modules, even when $C$ itself is
unbounded. For example, after forgetting $p$, the inclusion of
the polynomial resolution with generators $c$ is a
quasi-isomorphism, by contraction of $(y,p-lc)$. The top $p$
and top $c$ tests implement the two changes of rings before
specializing any cohomology class.

Consequently the section is an invertible map of lines
$\Delta\to\det V[N-2\chi]$. Define \eqref{pairedline} by this
map. It is pulled back from the base. More explicitly, in frames
it is the ordinary determinant isomorphism from $E\to A\to V$,
the two dual copies of $F$, and the shifts, times a permutation
sign depending only on $(a,f,N)$. The test showed this before
any specialization of $\delta$, since neither $l$ nor $\delta u$
enters the coefficient. There are no free functions of the
fields in this comparison. By the inverse adjunction,
$\widetilde g$ is now exactly $\epsilon_B$ with that coefficient
identification.

\emph{Substitution.}
Pull back \eqref{keepdual} along $S\to D$, and only then evaluate
the finite dual at $1$. For a basis monomial in $c,y$, the
functional in \eqref{keepdual} retains all complementary $b$
coefficients of $T_E$ times that monomial. The identification
\[
 R\otimes_P\operatorname{Hom}_P(D,\omega_A)
       \simeq \operatorname{Hom}_R(S,R\otimes_P\omega_A)
\]
commutes with the left $D$-action. Thus a coefficient $p_i$
specializing to $\tau_i(b)$ now acts by multiplying the argument
of the functional by $\tau_i(b)$, with the displayed Koszul sign.
Equivalently expand $T_E\gamma$ in $c$ first, keeping all $b$
coefficients, use the perfect pairing
$d\mapsto[d\,\cdot\,]_{\rm top\, b}$, and then extend scalars.
This gives \eqref{pairedformula} for every monomial and hence
for the map of complexes. Pulling back the output of $g$ in place of
its adjoint would lose these terms. For instance, take one
$b,c$ pair, one kernel coordinate $u$, $l=0$ and
$\mathsf Qb=0$. On $\gamma=c$ we have $g(c)=0$ but
$\widetilde g(c)(b)=\dR u\,p$. At $\xi=0,\ p=b$ the
paired answer is $-\dR u$. The missing term is exactly
the value on the nonunit argument.

\emph{Independence and descent.}
The ordered product is equivariant under changes of frames.
The $p'$ product transforms against the volume of $E$, and
the two $F$ blocks have opposite determinants. A new splitting
of $A\to V$ gives the same formula by the wedge with $\nu$.
For ordered sums, $T_E$ and each projected pair are even.
An even volume crosses the other block without sign.
The polynomial comparison \eqref{singlevol} uses tensor order.
This proves the sum assertion for the maps of lines by the
same adjunctions, which compose by evaluation at the two units.

For stabilization it suffices to add a single identity pair
to the kernel of the evaluation. It is important to check its
counit, since an arbitrary sign for every extra equation would
change the node calculation. Write $\mathsf Qb=z$ for that
summand. The dual two-term complex is contractible, so test its
zero-section adjoint on the zero section, an equivalence in this
case. Then $\mathsf Q y=-c$ and $p'=-c$. On the inclusion of
the unit of the contractible $(y,c)$ pair the remaining map is
\[
                   b\longmapsto
          [\,\dR z\,c\,b\,]_{bc}=-\dR z .
\]
By \eqref{singlevol} it is precisely the polynomial counit for
the extra field equation. Under finite adjunction this is the
identity on the resolved zero section. This gives $+1$ for the
whole added pair, with no reference to the value of the original
operation. In particular increasing $a$ and $f$ together changes
neither the comparison with the intrinsic determinant nor its
normalization.

Here are details ensuring that these checks suffice for perfect
complexes. Compare \eqref{pairedline} to the graded determinant
isomorphism obtained by duality and the evaluation triangle,
with its order fixed. The latter is functorial for equivalences
and for acyclic cancellation, by the determinant functor or the
presentation calculation of \cite[Appendix A.1]{T}. Their ratio
on a split chart is a constant sign by the top-coefficient
calculation. The identity-pair calculation proves that this
ratio depends only on $\chi,N$. A free evaluation presentation
exists locally by adding contractible pairs mapping onto $V$.
Indeed on an affine chart represent evaluation by a map
$A\to V$ and add $[V\xrightarrow{1}V]$ with evaluation the
identity on its degree-zero term. This extra evaluation is
homotopic to zero. The resulting kernel complex represents
the specified fiber of evaluation.
The constant times the intrinsic determinant isomorphism
therefore defines a global map and gives exactly our comparison
on each chart. The descended isomorphism of lines is pulled back
from the classical base. We need no descent of local homotopies on
the derived field space. The coefficient calculation works
over the base ring itself, including its nilpotents.

Finally keep the same sign relative to the graded determinant
for $B=M_-^\vee[-1]$, inserting
$R_{\fl}^{-1}=\det U\otimes(\det M)^{-1}$ in degree zero.
In equal-sized presentations with a comparison of their graded
terms this means using the same projection with the variation
kernel in $T_E$ and with its volume converted to the field
volume by this determinant ratio. To see this one may repeat
the top $p,c,b$ tests with independent matrices and independent
frames for the two complexes. The determinants of the two
equation frames no longer cancel and the two degree-zero volumes
are compared by their quotient. They give exactly the stated
ratio. This assertion about lines needs no common resolution
over the whole base. All the constructions commute with tensoring
by perfect coefficients. If the source is supported, equality
of the maps to the dualizing module induces equality of their
lifts to local cohomology by adjunction.
\end{proof}

\section{The ordinary fiber and its residue homotopy}\label{s:zero}
\subsection{A square of cotangent complexes}
We use $t=0$ throughout this section. We include broad flags from
the start. Here $Z'$ denotes $\VV_Y(B)$, with universal fields
$\varphi,\xi$. It has a map to $V$ by evaluation of $\varphi$.
Let $C'=C\times_S Z'$.
For the curve over $S$ put
\[
 L_C^\Sigma=\fib(\mathbb L_C\to i_*\mathbb L_\Sigma),
 \qquad i:\Sigma\hookrightarrow C .
\]
All fibers, pullbacks and tensor products of complexes are derived.
We suppress inverse images in the formulas. The gerbes of the
marked points are relatively \'{e}tale for cotangent complexes.
The triangle for $L_C^\Sigma$ has first term
$\pi^*\Omega_S(-\Sigma)$ and last term $\mathbb L_{C/S}$.
This is obtained by taking the fiber of the two absolute
cotangent triangles. The dual of its boundary gives the pointed
Kodaira--Spencer map, as differences of lifts must preserve the
markings. Adding the ordinary $x$ uses the map of these triangles
for forgetting its tangency condition, before stabilization.

Let $R=\pi_*(K|_\Sigma)$ denote the residue bundle, i.e.\ the
direct image of the restriction of $K$. Put $D=\RR\pi_*K$,
writing $\RR\pi_*$ for derived image to avoid ambiguity below.
The trace of the residue sequence is the data
\begin{equation}\label{res}
 D=\RR\pi_*K\xrightarrow{\res} R\xrightarrow{\sum}\OO,
 \qquad \mathsf Q T+T\mathsf Q=\sum\res .
\end{equation}
Here $T$ is of degree $-1$. The specified homotopy is obtained
by the trace $\fib(D\to R)=\RR\pi_*\omega_\pi\to\OO[-1]$.
With differential $(u,b)\mapsto(\mathsf Qu,\res u-\mathsf Qb)$
we write the trace as $T(u)-\sum b$. This fixes the sign of
the residue convention. The degree $-1$ cochain
$\mathfrak w=T(W(\varphi))$ then has differential $P(e_V)$.
These assertions can be read in the cone model even when there
is no ordinary trace of a logarithmic section.

\begin{lem}\label{l:freeks}
At $t=0$ the map $\kappa$ projected to $\Omega_S$ is the
backward-rotated boundary
\[
 B=\mathbb L_{Y/(S\times V)}[-1]\longrightarrow\Omega_S
\]
of the cotangent triangle over $V$. In this identification
$\theta$ is the relative derivative of $\mathfrak w$, and
the nullhomotopy \eqref{null} is identified with its lift
$\dR_{Y/V}\mathfrak w$. In particular the lift includes the
correction at every broad marking.
\end{lem}
\begin{proof}
Write $L=\mathbb L_{Z'/V}$ and $L_r=\mathbb L_{Z'/(S\times V)}$.
There is a pushout description on $C'$
\begin{equation}\label{push}
 K\mathbb L_{C'/V} \simeq
 (K L_C^\Sigma)\underset{\omega_\pi\otimes\Omega_S}{\coprod}
 (K\otimes L).
\end{equation}
Indeed the ordinary cotangent pushout before reduction at the
marks uses $\mathbb L_C,\Omega_S,L$. Passing from its first
two terms to $L_C^\Sigma,\Omega_S(-\Sigma)$ removes the identical
quotient $i_*\Omega_S$ from both. Tensor by $K$.
This argument is valid at nodes because the cotangent complexes
are retained.

Pull back the absolute version of \eqref{gauss} to $C'$ and
take differentials over $V$. The change of frames cancels also
for absolute differentials. In the pushout its curve projection
is $G_{\rm rel}$ and its other data, after direct image, belong to
\[
 \mathcal H=(D\otimes L_r)
    \mathop{\times}_{R\otimes L_r}(R\otimes L).
\]
Indeed the component from $K L_C^\Sigma$ has zero restriction
to the marks. The two data in $\mathcal H$ are
\begin{equation}\label{ab}
 A_0=\sum_j\xi_j\dR_r\varphi_j-\dR_r Q_0,\qquad
 B_0=-\dR_{Z'/V}\res Q_0,\qquad Q_0=\sum_j q_j\varphi_j\xi_j .
\end{equation}
The absent term in $B_0$ is $\xi_\Sigma\,\dR_{Z'/V}e_V=0$.
Here $\dR_r$ holds $S,V$ fixed. In the homotopy pullback
the agreement is that of the restrictions of one form.
In particular the vanishing of the first term at the flags
uses the given map to $V$.

We now compute the comparison in the fiber of restriction
to the gradient graph. In particular the argument must carry
a homotopy there. Put $r:L\to L_r$, $F(L)=\fib(r)$, and use
the equivalence $F(L)\simeq\Omega_S$ from the relative cotangent
triangle. Write $\Sigma_R$ for summation of the residues.
The total fiber of the square defining $\mathcal H$ is
\[
 \fib(D\otimes L\to\mathcal H)
   =\fib(D\to R)\otimes F(L).
\]
There is a natural map
\begin{equation}\label{boundary}
  \rho:\mathcal H\longrightarrow F(L),\qquad
  (A,B_0,u)\longmapsto(-\Sigma_R B_0,-T A+\Sigma_R u).
\end{equation}
Here $u$ is the compatibility between $\res A$ and $rB_0$.
In the cone model the differentials are
\begin{align*}
 (A,B_0,u)&\longmapsto
 (\mathsf QA,\mathsf QB_0,\res A-rB_0-\mathsf Q u),\\
 (x,y)&\longmapsto(\mathsf Qx,rx-\mathsf Qy).
\end{align*}
Equation \eqref{res} makes \eqref{boundary} a chain map.
Intrinsically the first entry is minus the sum on the absolute
flag term. Its relative image is trivialized by first using the
compatibility and then the homotopy of the sum of residues.
This defines the map of homotopy limits without choosing
splittings of any bundle.

To relate $\rho$ to the curve boundary, pull it back along
$D\otimes L\to\mathcal H$. There it is nullhomotopic by
$C\mapsto(-TC,0)$. More explicitly, write a total fiber element as
$(C\,;A,B_0,u)$, where the last three entries have the
fiber shift. The trace of degree $-1$ to $F(L)$ is
\[
 (C\,;A,B_0,u)\longmapsto
       (TC-\Sigma_R B_0,-TA+\Sigma_R u).
\]
The differential in the last three entries is
$(rC-\mathsf Q A,\res C-\mathsf Q B_0,
-\res A+rB_0+\mathsf Q u)$. Substitution verifies
anticommutation with the differential, and on the first
factor of the total fiber this is the prescribed trace of
\eqref{res}. The boundary inserts $(0\,;-A,-B_0,-u)$.
Thus $\rho$ is the negative
of the traced boundary for $D\otimes L\to\mathcal H$, in
the convention where a lifted cocycle has boundary the
differential of its lift. This computation identifies the
map and the homotopy simultaneously, by the universal property
of a cofiber. The two boundaries coming from \eqref{push}
are opposite. Indeed the common term maps into the two summands
by $(+1,-1)$, and after projection to their two quotients
the cone coordinate enters the two lifted differentials with
opposite signs. Consequently the curve pairing followed by
pointed Kodaira--Spencer is \eqref{boundary} on the other
data of the absolute form. This uses the backward rotation
for tangent deformation complexes. The sign can also be read
off from the term $\xi(\dR_S\delta)u$ in the two-term model
below. The identifying homotopy here is induced by the image
of the absolute form in the pushout. It is constant on the
gradient graph, since the absolute polynomial identity
\eqref{null} holds there before passing to the two quotients.

To finish the comparison, decompose \eqref{ab} additively.
The first part is $\sum\xi_j\dR_r\varphi_j$ with its zero
at the flags. Its image is $(0,-\tau)$, where $\tau$ is its
relative Serre trace, including the flag homotopy. By \eqref{dual}
this is the tautological relative covector in degree $-1$.
The second part is the pair of negative differentials of $Q_0$
and its residue. Under $\rho$ it is the differential of
\begin{equation}\label{correction}
                  (\dR_{Z'/V}T(Q_0),0).
\end{equation}
Indeed the first coordinate of this differential is
$\dR_{Z'/V}\Sigma_R\res Q_0$ and the second is
$\dR_rT(Q_0)=T(\dR_rQ_0)$ with the tensor sign. The relative
derivation holds the coefficients on $S$ fixed. The absolute
derivation in the first coordinate differentiates these
coefficients as well. This distinction avoids any use of a
flat connection on the family.

More intrinsically $T(Q_0)$ is a path with endpoint the
sum of the residues of $Q_0$. Apply the absolute derivation
over $V$ to that path, and then project to the relative
derivation over $S\times V$. This is precisely the homotopy
\eqref{correction} of the second part in $F(L)$. In a
non-strict model its flag path is the image of the restriction
path of $Q_0$, which is the term $\Sigma_R u$ in \eqref{boundary}.
The description uses maps of complexes of sheaves over the
ground field for the derivations. No claim of $\OO$-linearity
for an absolute derivation is needed.

Let $i_\theta:Y\to Z'$ be the graph, and on pulling back a
cotangent complex apply the differential of $i_\theta$.
The equality just obtained has the form
\[
 K=(0,-\tau)+\mathsf Q(\dR_{Z'/V}T(Q_0),0),\qquad
                           i_\theta^*K=0 .
\]
It is an equality with the displayed homotopy. In the fiber
of restriction to the graph, the pair $(K,0)$ therefore
represents
\[
          \big((0,-\tau),-(\dR_{Y/V}T(W),0)\big).
\]
For example, if $\widetilde\tau$ lifts the tautological
relative covector, adding the differential of
$(\widetilde\tau,0)$ in the same fiber gives the representative
with base boundary $\mathsf Q\widetilde\tau$ and graph primitive
$i_\theta^*\widetilde\tau-\dR_{Y/V}T(W)$. Changing the lift by
$H_0$ changes these two entries by the single fiber boundary
$(\mathsf Q H_0,i_\theta^*H_0)$. There is no resetting of a
lift separately on the graph.

For clarity about globality, the restriction fiber just used
is taken on global sections, in the domain using weight one
for scaling $\xi$ and its differential, and in the codomain
using all sections on the graph. The map is restriction of
the weight-one subcomplex, without any equivariance assumption
on the graph. The projection formula for the affine linear
space $Z'\to Y$ identifies its weight-one functions with
$B^\vee$. Both base fibers $F(L)$ identify naturally with
the pulled-back $\Omega_S$. Thus the displayed fiber is the
mapping complex from $\operatorname{cofib}(\theta)$ to
$\Omega_S$. All the comparison maps were constructed from the
absolute form, the two cotangent triangles, the traced residue
triangle and the two derivations. Applying derived global
sections preserves the finite limits used in this construction.
The split coordinates merely evaluate those maps. This proves
the asserted comparison as a map on the cofiber used in
\eqref{loopclass}, including its graph homotopy.
\end{proof}

\begin{remark}\label{l:ks}
Here are sign conventions in the narrow case $V=0$.
Write $U=[A\xrightarrow{\delta}F]$. Use even coordinates $u,\xi$ in $A,F^\vee$ and odd coordinates $b,p$
in $F,A^\vee$, with
$d_{\rm int}b=\delta u$, $d_{\rm int}p=\delta^t\xi$.
We put coefficients on the right. In these coordinates the
pairing $B\otimes U\to\OO[-1]$ evaluates $F^\vee\otimes F$
with a plus sign and $A^\vee\otimes A$ with a minus sign.
These signs make the pairing a chain map with the indicated
differentials. With unshifted differentials the relative
covector is $(\dR_{Y/S} b)\xi-(\dR_{Y/S}u)p$.
Let $L=(\nabla b)\xi-(\nabla u)p$ be the lift given by
connections on $F,A$. In holomorphic frames with the local
trivial connections the backward-rotated arrow gives
\[
 d_{\rm int}L=\xi\,(\dR_S\delta)u .
\]
If $\mathfrak w$ is represented by $\alpha(u)b$ with
$\alpha(u)\delta u=0$, its relative differential gives
$\xi=\alpha$, $p=-(\dR_A\alpha)^t b$, with $\dR_A$ denoting
fiber differentiation. Writing $\nabla_S$ for horizontal
differentiation, we have
\[
 \theta^*L-\dR\mathfrak w=-(\nabla_S\alpha)b .
\]
The right side is the primitive for the unshifted formula.

For the loop calculation we use one-forms of degree one, i.e.
$\Omega_S[-1]$. If $s$ denotes this shift on forms,
the total differential satisfies $\mathsf Qs=-s\mathsf Q$.
With holomorphic differentials on the left the shifted formula
is therefore $-\mathsf Q(sL)$, and its primitive on the
gradient is $+(\nabla_S\alpha)b$ in the shifted notation.
This calculation also holds with smooth connection splittings
in a Dolbeault resolution, taking $\mathsf Q=\bpartial+d_{\rm int}$
with the total signs. The curvature terms are computed below.
\end{remark}
\subsection{The supported trace at narrow markings}

We compute after restriction by $D_0\to E_0$. Thus the forms in the
trace are now ordinary forms on the smooth spin stack $S$. Chern forms
are normalized so that a Hermitian line of curvature $R$ has first
Chern form $-R/(2\pi i)$. Equivalently, the comparison of a raw
Dolbeault trace in bidegree $(j,j)$ with complex cohomology includes
$(2\pi i)^{-j}$, with holomorphic differentials written first.

We specify why the projection with compact support used below
calculates Lemma~\ref{l:trace}. Work first in the polynomial
coordinates of $A$. The map from local cohomology along the
zero section to Dolbeault cohomology with proper support over
the base is induced by analytifying with support and enlarging
the support to fiberwise compact sets. One can use the
relative complex of a neighborhood of the zero section and
its punctured complement, followed by a cutoff equal to one
near zero. The map respects changes of bundle frame and commutes
with the finite exterior adjunction on $F$. Integrating its
image against the relative holomorphic volume, with factor
$(2\pi i)^{-a}$, is invariant under the field circle. Hence
it suffices to compare on weight zero. On the polynomial
residue generator of Lemma~\ref{l:trace}, in the ordered
coordinates of \eqref{singlevol}, the one-coordinate
calculation is the Cauchy integral
$(2\pi i)^{-1}\int_{|v|=\epsilon}\dR v/v=1$, in the
positive boundary orientation. Tensoring in the interleaved
order gives one in any rank. Equivalently the composite with
the global arrow \eqref{weighttr} is an endomorphism of the
structure sheaf equal to one in every frame. This identifies
the map globally, including after tensoring by the exterior
coefficients. It also justifies passage to a finite supported
Koszul representative in the subsequent calculations.

\begin{lem}\label{l:mq}
Suppose all the old markings are narrow. Put
$U=\RR\pi_*\bigoplus_j L_j$ and $\chi=\rk U$.
At $t=0$, before multiplication by $(-1)^\chi$, the supported trace
restricted to $D_0$ gives the localized Euler class in
\cite[Proposition 5.5]{CLL}, Poincar\'e dualized on $S$.
After multiplication by $(-1)^\chi$ it gives the narrow
Fan--Jarvis--Ruan class. The statement holds before the pushforward
from the spin stack.
\end{lem}

\begin{proof}
\emph{A presentation and its two differentials.}
The fixed fiber at each old marking is zero. The triangle for
restriction to these markings and relative duality give
\[
 \RR\pi_*\bigoplus_j L_j(-\Sigma)\simeq U,\qquad
 B=\RR\pi_*\bigoplus_j K L_j^{-1}\simeq U^\vee[-1].
\]
Use a resolution $U=[A\xrightarrow{\delta}F]$ with chain maps for
the traces of the monomials of $W$ as in \cite[Lemma 5.2]{CLL}.
Here it is the composite with $\RR\pi_*\omega_\pi\to\OO_S[-1]$
that is represented. We write $a=\rk A$, $f=\rk F$, $X=\Tot(A)$
and denote the tautological vector by $u$. With all bundles pulled
back from $S$ when necessary, the data of
\cite[(5.5), Lemmas 5.3 and 5.4]{CLL} are
\[
 \beta=\delta u\in F,\qquad \alpha=\alpha(u)\in F^\vee,\qquad
 \alpha\beta=0,\qquad \{\alpha=\beta=0\}_{\rm red}=S .
\]
Indeed on $\beta=0$ the functional induced by $\alpha$ is the Serre
pairing with $\dd W(u)$. If it vanishes, the field vanishes on the
smooth locus of every component by nondegeneracy of $W$.

Write $Y=\VV(U)$ with odd variables $b$ in the expression
$\dR_{\rm int} b=\beta$. Thus a covector applied to $b$ is a
degree $-1$ Koszul generator. On $\VV_Y(B)$ use an even variable
$\xi$ in $F^\vee$ and odd variables $p$ with
$\dR_{\rm int}p=\delta^t\xi$. In this presentation
\begin{equation}\label{eq:mq-theta}
 \theta^*\xi=\alpha,\qquad
 \theta^*p=-(\dd_u\alpha)^t b.
\end{equation}
In fact the trace of the potential on the derived fields is the
degree $-1$ function $\alpha b$. This follows by evaluating the
monomial chain maps, since exactly one factor must have degree one.
Its relative differential represents the gradient by duality.
Differentiating $\alpha\beta=0$ in $u$ gives the chain map identity
in \eqref{eq:mq-theta}.

Use Chern connections on $A,F$, respecting the direct sums by
field, with $(1,0)$ parts $\nabla$ and curvature
$R=[\bpartial,\nabla]$. Put
\[
 H=R_Au,\qquad
 \ell=\nabla_S\beta,\qquad \rho=\nabla_S\alpha .
\]
The subscript denotes differentiation holding $u$ horizontal.
For clarity, $a$ in this local calculation is a rank, unrelated
to the variable of the source Koszul complex.
All exterior variables, including holomorphic and antiholomorphic
one-forms, anticommute with the odd Koszul variables. We denote the
sum of $\bpartial$ and the internal differential by $\mathsf Q$.
We have
\begin{align*}
 \nabla\beta&=\ell+\delta\nabla u,&
 \bpartial\ell&=R_F\beta-\delta H,\\
 \nabla\alpha&=\rho+(\dd_u\alpha)\nabla u,&
 \bpartial\rho&=-\alpha R_F-(\dd_u\alpha)H .
\end{align*}
The second column follows by applying $\bpartial$ to the first
and using $\bpartial\nabla u=H$.

By Lemma~\ref{l:freeks} and Remark~\ref{l:ks} the linear function of the shifted
pairing after restriction to $D_0$ is
\begin{equation}\label{eq:mq-twist}
 q=\xi\ell+H p-\xi R_F b,\qquad
 \mathsf Qq=0,\qquad \theta^*q=\mathsf Q(\rho b).
\end{equation}
Here $H p$ means $\sum_i H_i p_i$.
For clarity, in the cotangent triangle use the horizontal lift
$-(\nabla b)\xi+(\nabla u)p$ with the boundary sign absorbed.
Its differential gives $q$, since
$\mathsf Q(\nabla b)=R_F b-\ell-\delta\nabla u$
and the $\delta\nabla u$ terms cancel.
At $\theta$ this lift is $-\nabla(\alpha b)+\rho b$.
Thus $\rho b$ realizes the specified graph homotopy. The last equality in \eqref{eq:mq-twist}
also follows from $\rho\beta+\alpha\ell=0$.

\emph{The zero section.}
Resolve $\xi=0$ by odd generators $c$ with $\mathsf Qc=\xi$.
In this resolution set
\[
 p'=p-\delta^tc,\qquad
 J_0=\sum_i\ell_i c_i-\sum_{i,j}(R_F)_{ji}b_i c_j .
\]
The Bianchi identity and the preceding formulas give
\[
 \mathsf Qp'=0,\qquad \mathsf Q J_0+q=H p'.
\]
On $Z$ the loop of Lemma~\ref{l:finite} is
$\rho b+J_0-Hy$ in these frames. Multiplication by the
orientation evaluates $y=0$ and inserts the top product of
$p'$ after pullback by \eqref{eq:mq-theta}. The result is the coefficient
of the top vertical holomorphic form on $X/S$ in
\begin{equation}\label{eq:mq-xi}
 \exp(\Xi),\qquad
 \Xi=\sum_i(\nabla\alpha)_i b_i+\sum_i(\nabla\beta)_i c_i
                -\sum_{i,j}(R_F)_{ji} b_i c_j .
\end{equation}
Indeed the vertical part of the exponent is
$-\sum_i(\nabla u)_i\theta^*p'_i$.
For the determinant signs use Proposition~\ref{p:paired}
with $E=A$. The product of the $a$ vertical terms in the
exponential is exactly $T_E$ after substitution. In particular
its ordered coefficient with the vertical forms first is
$(-1)^{a(a+1)/2}\prod_i\theta^*p'_i$. The remaining projection
is in the order $b_1c_1\cdots b_fc_f$. All signs here are
those of the adjoint \eqref{keepdual} and the volume rule
\eqref{singlevol}. The rank-one check below is a second
verification, with the scalar already fixed over the base.

After pullback the differential on \eqref{eq:mq-xi} is
$\mathsf Q=\bpartial+\iota_{(\beta,\alpha)}$, with
$\mathsf Q b=\beta$ and $\mathsf Qc=\alpha$.
Directly $\mathsf Q\Xi=-\dd(\alpha\beta)=0$.
The trace consists of the paired top projection in $b,c$, with
support, followed by integration on $X/S$. The first operation
combines the projection for $\xi=0$ with the counit for the derived
equations $\beta=0$. This description uses their Koszul resolutions
and imposes no regularity on either set after pullback.

\emph{From support to a Gaussian.}
The top projection must be applied to a representative with support.
Indeed, the projection on global forms alone can lose a localized
class. Let $\dagger$ denote the Hermitian adjoint and set
\[
 T_0=\beta^\dagger b+\alpha^\dagger c,\qquad
 U_\lambda=\exp(\Xi-\lambda\mathsf QT_0),\qquad \lambda\geq0.
\]
Thus $\mathsf QU_\lambda=0$ and
$\dd_\lambda U_\lambda=-\mathsf Q(T_0U_\lambda)$.
The Dolbeault resolution of the Koszul complex is fine, and the
complex has cohomology supported on the compact zero section.
It follows that the map from its compactly supported hypercohomology
to ordinary hypercohomology is an isomorphism. This also follows by
applying the two functors to the cohomology sheaves and using
the bounded filtration. On $X\setminus S$ the primitive
\[
 G_1=\int_1^\infty T_0 U_\lambda\,\dR\lambda
 \quad\text{satisfies}\quad \mathsf QG_1=U_1 .
\]
The scalar in $\mathsf QT_0$ is
$\|\beta\|^2+\|\alpha\|^2>0$ there. For a cutoff $\zeta_R$ equal to
one inside a ball of radius $R$ and zero outside twice that radius,
\[
 U_1-\mathsf Q\big((1-\zeta_R)G_1\big)
\]
is therefore a compactly supported representative of the class
of $U_0$. This argument can be made for each holomorphic form
degree, which $\mathsf Q$ preserves.

The fiber scaling $u_j\mapsto v^{q_j}u_j$, $v>0$, gives
$\beta_j$ weight $q_j$ and $\alpha_j$ weight $1-q_j$.
On the sphere bundle of $A$ the sum of their squared norms has
a strictly positive minimum when $A$ has positive rank.
Every point outside the ball is a weighted dilation of a point of
that sphere. Thus the scalar in $\mathsf QT_0$ grows at least as
a positive power of the radius. The other factors have polynomial
growth. On the annulus of the cutoff, $G_1$ and $U_1$ consequently
decay faster than every inverse power of $R$.
The paired top projection of the compact representative can be
integrated against a smooth closed test form from $S$ and the
limit taken as $R\to\infty$. Its integral is the integral of the
paired top projection of $U_1$. For $A=0$ no cutoff is needed.
All choices of metrics and cutoffs can be made on the orbifold
using invariant partitions of unity.

\emph{The Euler class and its sign.}
Write $s_0=\beta-\alpha^\dagger$ and use the full unitary
connection for $\dR_\nabla$. Since $\alpha\beta=0$,
$\|s_0\|^2=\|\beta\|^2+\|\alpha\|^2$. Holomorphicity of $\alpha,\beta$
gives
\[
 \Xi-\mathsf QT_0
 =-\|s_0\|^2-(\dR_\nabla s_0^\dagger)b
             +(\dR_\nabla s_0)c
             -\sum_{i,j}(R_F)_{ji}b_i c_j .
\]
The coefficient of $b_1c_1\cdots b_fc_f$ in its exponential,
divided by $(2\pi i)^f$, is the complex form of the
Mathai--Quillen representative \cite{MQ} for $s_0$.
Indeed the two odd variables in each unitary coordinate are the
complex and conjugate coordinates for the real exterior integral.
For a line the formula is
\[
 \frac{e^{-\|s_0\|^2}}{2\pi i}
 \big(\dR_\nabla s_0^\dagger\wedge\dR_\nabla s_0-R_F\big).
\]
On a fiber with $s_0=z$ the density is
$\pi^{-1}e^{-|z|^2}\,\dR x\wedge\dR y$ for $z=x+iy$.
At the zero section the form is $-R_F/(2\pi i)$.
This fixes the orientation in every rank by products of lines.
The equality with the invariant formula follows by polynomial
identity in the even curvature entries, first for diagonal curvature
and then by unitary change of basis and polarization.
The factor $(2\pi i)^{-f}$ also equals the product of the
relative trace factor $(2\pi i)^{-a}$ and the comparison factor in
codimension $f-a$.

Since $s_0$ is proper in the fiber directions, this rapidly decreasing
representative computes the localized Euler class pushed to $S$.
For instance one can compare the Gaussian Thom form with a
compactly supported Thom form by radial transgression on the
complement of the zero section of $F$ and then pull back by $s_0$.
The decay estimate just proved makes the boundary term at infinity
zero. To check which component is selected by the trace, recall
that extracting the top vertical form takes holomorphic degree
$j$ on $X$ to horizontal degree $j-a$. Use the circle subgroup
of the weighted scaling, clearing denominators.
Assign $b_i,c_i$ respectively the weights
$q_j,1-q_j$ on the block of field $j$. Each summand of $\Xi$
has weight one and $T_0$ has weight zero. Each summand of $\Xi$
has holomorphic degree one, whereas $\mathsf QT_0$ has holomorphic
degree zero. The top Koszul product has weight $f$. Hence a term
of holomorphic degree $j$ after projection has weight $j-f$ and
integrates to zero unless $j=f$. This shows directly that the
selected component is the entire pushforward. When $f-a<0$ both
sides vanish.

Finally $\beta+\exp(i\vartheta)\alpha^\dagger$ has the same squared
norm for every real $\vartheta$. It joins $s_0$ to the section with
the plus sign in \cite[Proposition 5.5]{CLL} through sections with
common compact zero locus. That proposition identifies the analytic
class with $(-1)^{a-f}$ times the localized Euler class. This is
the asserted normalization.
\end{proof}

\subsection{The free evaluation formula}
Use the polynomial presentation of
\cite[\S4.2, Steps 1--4]{PV} and \cite[(4.2), (4.35)]{KL}.
It gives $U=[A\to F]$, a surjection $e_V:A\to V$ and
\begin{equation}\label{eq:free}
 X=\Tot(A),\qquad \beta=\delta u,\qquad
 \alpha\beta=P(e_Vu),\qquad A'=\ker e_V .
\end{equation}
We use the sign of the cosection in (4.2) of \cite{KL}.
In these terms $T(W(\varphi))$ is $\alpha b$. In fact the
chain map for the residue triangle sends the degree-zero
monomial to its evaluations. The chosen homotopy of their
sum evaluates on exactly one degree-one argument to give
the coefficient of $b$. This is the construction of the
cosection. Differentiating in the directions with zero evaluation
gives the gradient with the logarithmic poles retained. On
$\beta=e_V=0$ the resulting functional on the cokernel is
ordinary Serre pairing. In particular the support of
$\{\alpha=\beta=0\}$ is $S$, by differentiation of
\eqref{eq:free} and the surjectivity of $e_V$.

There is a possible ambiguity if one uses only the identity
$\alpha\beta=P(e_Vu)$ as an equality of functions. We record
why the presentation here represents the prescribed path.
For each monomial write $C_M$ for the tensor of symmetric
powers of the field complexes, $R_M$ for its evaluation bundle
at the flags fixed in all its variables, and
$E_M=\fib(C_M\to R_M)$. The two triangles of
\cite[(4.22)]{PV} are the multiplication map into the
logarithmic residue triangle followed by its trace.
For the use of \cite[(4.20)]{PV}, the map on the diagonal
is the natural map to the \emph{image} ideal. Indeed if $J$
is the ideal of a product marking and $I$ the diagonal ideal
at the marking, then $J/IJ\to J/I$ is surjective and its
kernel $I/IJ$ need not vanish. The multiplication map factors
through this surjection. Equivalently use the square of
multiplication and restriction to induce the map of fibers,
then apply derived direct image. At the
other flags the residue is zero since a nonfixed variable
evaluates to zero. Thus the resulting map
$\tau_M:E_M\to\OO_S[-1]$ restricts on $R_M[-1]$ to the
summation map with the cone sign of \eqref{res}.
The space of such maps with the specified restriction is the
space of nullhomotopies of the sum of monomial evaluations.
This follows by mapping the fiber triangle to $\OO_S[-1]$.
Moreover the restriction target
$\operatorname{Map}(R_M[-1],\OO_S[-1])$ is discrete, since
$R_M$ is a bundle on a classical stack. Consequently equality
of the morphisms $\tau_M$ in the derived category with that
restriction determines the same component of the space of
paths. The simultaneous chain models of \cite[\S4.2]{PV}
represent precisely these $\tau_M$. Evaluation on the universal
field, followed by summation with the coefficients of $W$,
therefore identifies $\alpha b$ with the required path before
differentiation. The resulting graph primitive is the one
used in Lemma~\ref{l:freeks}. This reasoning is used on the
ordinary spin space only.

For clarity write $a=\rk A$ and $f=\rk F$ in this calculation.
Use the supported top projection of Lemma~\ref{l:mq}. In ordinary
Dolbeault coordinates we normalize it by
\begin{equation}\label{eq:freeproj}
 \frac{1}{(2\pi i)^f}\int_{X/S}
  \operatorname{top}_{bc}\!
     \left[\exp(\Xi)\,e_V^*\Phi\right]_{\rm supp}.
\end{equation}
The brackets mean projection from the Koszul complex with
support, before integration. In this section the raw expression
excludes the final factor $(-1)^\chi$ of the spin normalization.
For even $N$ the vertical projection in this formula uses
precisely \eqref{pairedline}. The displayed factor of
$2\pi i$ includes the conversion of the horizontal degree
and the external normalization explained in \eqref{balnorm}.
The differential-form expression itself makes sense for
all $N$.

\begin{prop}\label{p:freeproj}
For $2h=N$ the supported construction with these
volume insertions has specialization \eqref{eq:freeproj}
in the indicated comparison convention. Before the scalar
comparison the ordered formula for the vertical projection
holds for every even $N$.
For arbitrary $N$, the right side of \eqref{eq:freeproj}
can equivalently be calculated with
$\exp(\Xi-\mathsf Q T_0)$ in place of the supported exponential
and ordinary integration of the resulting rapidly decreasing form.
\end{prop}
\begin{proof}
Here $B=[F^\vee\to(A')^\vee]$. Choose a smooth splitting
$A=A'\oplus V$ and a smooth $(1,0)$ connection preserving the
splitting and flat on $V$. Keep the original holomorphic
$(0,1)$ operator. Its projection onto $V$ is the usual
$\bpartial$ because the quotient is holomorphic. Thus
$e_V[\bpartial,\nabla_A]=0$. The connection on $A$ is used
only for horizontal lifts. The connection on $F$ in the
Gaussian calculation is still unitary. In particular
$R_Au$ has values in $A'$. Replace $p,p'$ in the proof of
Lemma~\ref{l:mq} by variables indexed by $A'$, using the
restriction $\delta|_{A'}$ and the derivative of $\alpha$
along $A'$. All the horizontal identities there still hold,
since the horizontal derivative of $P(e_Vu)$ is zero.
In the vertical part the missing differentials are exactly
the quotient volume $e_V^*(dv_1\cdots dv_N)$. Wedge with
this volume kills every other term involving a quotient
differential. More explicitly, the component using all vertical kernel
differentials and the full volume on the quotient is
\[
 \prod_{i\in A'}\big(-\nabla u_i\,\theta^*p_i'\big)
           \ \exp(\rho b+J_0)\ e_V^*\Phi .
\]
Here the product uses a frame of $A'$. It is \eqref{pairedformula}
on the cycle of Lemma~\ref{l:finite} when $N$ is even. The
horizontal splitting of the vertical forms does not affect
this top component. Thus the projection gives
\eqref{eq:freeproj} with the same comparison of lines on
every presentation. In particular
\[
 \mathsf Q\big(\exp(\Xi)e_V^*\Phi\big)
       =-\dd P(e_V)\wedge\exp(\Xi)e_V^*\Phi=0 .
\]
The compact representative and the annular estimate of
Lemma~\ref{l:mq} apply to this product, since the scalar in
$\mathsf Q T_0$ is still $\|\beta\|^2+\|\alpha\|^2$.
They give the last assertion. This calculation alone makes no
identification with an analytic thimble invariant.
\end{proof}

\section{Periods of the finite-dimensional Euler class}\label{s:period}

\subsection{A relative Euler class for the endpoint}

Let $V=\C^m$ be the sum of the fixed evaluation spaces and put
$P=\sum_i W_{\gamma_i}$ on $V$. Write
\[
 Z=P^{-1}(0),\qquad Q_\delta=\{x:\Re P(x)\le\delta\},
 \qquad \delta\ge0 .
\]
As in Lemma~\ref{l:mq} use $X=\Tot(A)$ over a compact smooth
rigidified spin base $S$, $\beta:A\to F$ linear, and now a
surjective evaluation $e:A\to V$ and a covector $\alpha$ with
$\alpha\beta=P(e)$. We assume the common zero locus of
$\alpha,\beta$ is the zero section. For the spin resolution it
suffices to know that at $\beta=e=0$ the induced covector on
the cokernel is the Serre pairing with $\dd W$. Indeed,
differentiating the identity at a common zero gives
$\dR P(e)\,\dR e=0$, whence $e=0$ by surjectivity and
nondegeneracy. Serre duality then forces the field to vanish.

\begin{prop}\label{p:relative-euler}
The section $\beta-\alpha^\dagger$ on $e^{-1}Q_0$ has an Euler
class supported at $S$. On $e^{-1}Z$ its cap product with the
ordinary homology image of an intersection homology class is
the cosection-localized operation of \cite[(3.9)]{KL}.
For fixed $e,\beta$ the supported class on $e^{-1}Q_0$ is unchanged
by replacing $\alpha$ by another such covector with the same
Serre pairing.
\end{prop}

\begin{proof}
On $e^{-1}Q_0$ one has
\[
 \|\beta-\alpha^\dagger\|^2
       =\|\beta\|^2+\|\alpha\|^2-2\Re P(e)
       \ge \|\beta\|^2+\|\alpha\|^2 .
\]
This proves the support assertion. Linear interpolation of
covectors preserves the potential identity and the pairing on
$\beta=e=0$, so the preceding common-zero argument applies for the
whole homotopy.

We first specify the space on which the cosection calculation
is made. If $m=2$, the cone $Z$ can be nonnormal. As in
\cite[Remark 3.3 and p.~25]{KL}, take its normalization and the
induced finite map
\[
 n:\widetilde Y=(e^{-1}Z)\times_Z\widetilde Z\longrightarrow
                              Y_Z=e^{-1}Z .
\]
This is the normalization of $Y_Z$ by smoothness of $e$.
Intersection homology is unchanged. Pull the bundle, section
and cosection back to $\widetilde Y$. Write $e_{\rm supp}$ for
the Euler class above restricted to $Y_Z$. Its formation commutes
with this pullback by naturality of the Thom class. If
$\widetilde v$ is the ordinary homology image of the lifted
intersection homology class, the projection formula with supports
gives
\[
 (n|_{n^{-1}S})_*\big(n^*e_{\rm supp}\cap\widetilde v\big)
                   =e_{\rm supp}\cap n_*\widetilde v .
\]
Thus the calculation on the normalization gives the desired
operation downstairs. For $m>2$ the hypersurface is normal by
isolatedness and the hypersurface depth bound. For $m=0$ the comparison is the narrow calculation.
For $m=1$ the homological calculation uses the reduced point
underlying the zero fiber. The same projection formula applies,
and there is no invariant state in this dimension.

On the resulting normal space use the decomposition of the homology image in
\cite[(3.3)]{KL} as a proper pushforward from a regularization
and a term supported on $\alpha=0$. On the latter the operation is
the ordinary Euler class of $\beta$. On the regularization the
pulled-back cosection factors through a quotient line
$\OO(-D)$ followed by the inclusion into $\OO$. With a Hermitian
splitting, $\beta$ lies in the kernel bundle and
$-\alpha^\dagger$ lies in the quotient line. The latter is the
negative adjoint of the divisor section of $\OO(D)$, so its
relative Euler class is minus the divisor class with support.
Complex conjugation on a line reverses orientation, and the
scalar $-1$ preserves it. Multiplicativity of Thom classes and
the projection formula now give exactly the two terms of
\cite[(3.9)]{KL}. Changing the splitting or metric gives a
homotopy with the same support.
\end{proof}

Here is the homological scope of this comparison. We use
Borel--Moore homology over $\C$. For $m\ge2$ the inclusion
\[
 H_m^{\rm BM}(Z)\longrightarrow H_m^{\rm BM}(Q_0)
\]
has image the subspace fixed by simultaneous grading monodromy.
It is injective for $m>2$, and for $m=2$ the kernel is the span
of the total divisor $[Z]$. In fact Alexander duality identifies
this map with restriction in degree $m-1$ from $V-Z$ to
$\{\Re P>0\}$. The former is homotopy equivalent to the mapping
torus of the Milnor monodromy and the latter to a fiber. This
follows directly by weighted rescaling on sectors of $\C^*$.
The Wang sequence gives the claimed image and kernel since
the reduced cohomology of the Milnor fiber is concentrated in
degree $m-1$. For $m=2$ the extra class is pulled back from
$\C^*$, hence dual to the total divisor. For $m=1$ there are
no invariant reduced classes. The case $m=0$ has no evaluation
condition. Compare the primitive cone description in
\cite[(2.35)--(2.36)]{KL} and \cite[(2.7)]{CKL}. In particular
this argument uses simultaneous monodromy only. Invariance at
each separate marking implies this simultaneous invariance.

\subsection{Relative periods and the Hodge component of the Euler class}

Keep the hypotheses of Proposition~\ref{p:relative-euler}, and
write $N=\dim V$, $a=\rk A$, $f=\rk F$, $\chi=a-f$.
Use the holomorphic weighted homogeneous data of the spin resolution,
with metrics respecting the weights. We put $P_e=P\circ e$ and
\[
 s_0=\beta-\alpha^\dagger,\qquad
 M=\|\beta\|^2+\|\alpha\|^2,\qquad
                  \|s_0\|^2=M-2\Re P_e .
\]
On $X$ use $\Xi,T_0,\mathsf Q$ of Lemma~\ref{l:mq}, now with
$\alpha\beta=P_e$. Let $\Pi$ take the coefficient of
$b_1c_1\cdots b_fc_f$. Write $\pi_X:X\to S$ for the projection.

\smallskip\noindent\emph{From a cone to a relative class.}
We use the cone realization of \cite[(4.25)]{KL}.
On a summand of dimension $m\geq2$ and potential $F_0$ take the
Borel--Moore class of the cone on a primitive cycle. Its Poincar\'e
dual with support on $F_0=0$ maps to
$H^m(\C^m,\{\Re F_0\gg0\})$ by enlarging supports. This fixes our
normalization of the primitive identification. Indeed off the
vertex one pulls back the cycle from the projective hypersurface.
Dualizing and restricting to $F_0=1$ gives the boundary and
residue identification for the projective complement, by naturality
of the Thom map for the punctured cone. In dimension two we use
the primitive summand, equivalently the quotient by the total
divisor in the preceding calculation. For several summands we take
the exterior product of the cone classes and push it into $Z$.
This is the map on Borel--Moore homology of \cite[(2.38)]{KL}
under the primitive correspondence \cite[(4.29)--(4.30)]{KL}.
Only the image with the separate invariances is used here.
On the dual side take the exterior product with support on the
product of the cones, then enlarge supports, with the conversion
for ordered chains explained below in Section~\ref{s:odd}. Evaluation on products
of thimbles gives the tensor product of the individual periods.
We retain this order of factors throughout.

Write $\mathcal R$ for the resulting cohomology-valued Euler
operation before the sign $(-1)^\chi$ and before stabilization.
It can be evaluated on a relative form $\omega$ vanishing on
$\Re P\gg0$ by
\[
  \mathcal R([\omega])=
      \left[(\pi_X)_*\big(s_0^*\tau_F\wedge e^*\omega\big)\right],
\]
where $\tau_F$ is a Thom form with bounded fiber support.
Indeed $M$ is proper and grows at least as a positive power of
the norm, by the weighted sphere argument of Lemma~\ref{l:mq}.
The two supports intersect in a compact set by the norm identity.
The same bound applies to relative primitives, so the formula
depends only on the relative class. On the image of the cone
classes it is precisely the cap product in
Proposition~\ref{p:relative-euler}, by smooth pullback and
duality with supports.

\smallskip\noindent\emph{The oscillatory representative.}
For a polynomial volume form $\Phi=\phi\,\operatorname{vol}_V$
of weight $h>0$, let $[\Phi]_{\rm osc}$ be represented by
$\exp(-P)\Phi$ with the following correction. On $\Re P>0$
a primitive is
\[
 B_\Phi=-\iota_{\mathcal E}\Phi
               \int_1^\infty t^{h-1}\exp(-tP)\,\dR t,\qquad
 \mathcal E=\sum_i q_i v_i\partial_{v_i}.
\]
Indeed $\dR\iota_{\mathcal E}\Phi=h\Phi$ and
$\dR P\wedge\iota_{\mathcal E}\Phi=P\Phi$.
Subtract $\dR(\zeta B_\Phi)$ with a cutoff in $\Re P$ equal to
zero near and below zero and one for $\Re P$ large.
On the cone of positive weighted dilations of a compact
cycle $\Gamma\subset\{P=1\}$ the period is
\[
               \Gamma(h)\int_\Gamma\iota_{\mathcal E}\Phi ,
\]
with $\Gamma(h)$ denoting the gamma function. This follows by
integration in the dilation variable. The correction contributes
zero at the infinite end by exponential decay. For separate
factors use the product of the cones, truncated at a large value
of the sum of the dilation variables. The same estimate and
Fubini give the product of the periods. These thimbles test
the tensor product of the invariant parts by the Milnor fiber
description and Thom--Sebastiani. In the case $N=0$ the
representative is simply $1$.

On an invariant summand of dimension $m$ the weight $h_i$ is an
integer by grading invariance. The form on its projective
complement is $\iota_{\mathcal E_i}\Phi_i/F_0^{h_i}$.
By the Griffiths--Steenbrink pole-order description
\cite[\S4.2]{Dol}, the oscillatory class lies in filtration
$F^{m-h_i}$ and its image on the associated graded is the
Jacobian class in this residue convention, including the factor
$\Gamma(h_i)$. We use the Tate shift in passing from primitive
cohomology to relative cohomology. Thus product forms of weight
$h$ give generators of $F^{N-h}$ modulo $F^{N-h+1}$ on the
space of inputs. Denote their pure Hodge projections of type
$(N-h,h)$ by $[\Phi]_{\rm gr}$.

Here are more details of the filtration assertion. Work on
one sector of dimension $m\ge2$. Write $F$ for its polynomial,
$h$ for its integral weight, $P$ for the smooth weighted
projective stack and $Q=\{F=0\}$ in $P$. The level $F=1$
is the finite torsor over $P-Q$ for the group of roots of
unity of order the integral degree of $F$. The invariant
form descends to the fraction just displayed.
Forms of pole order at most $h$ in top degree belong to
$F^{m-h}$ of the complement. Locally this follows by reducing
poles of exact forms in a normal coordinate to the smooth
divisor. More explicitly the subcomplex in degrees $p\ge m-h$
with poles of order at most $p-(m-h)+1$ contains the logarithmic
complex truncated at $m-h$. Its quotient is acyclic, by pairing
a tangential pole $z^{-a}$ with $-a z^{-a-1}\dR z$ in the
successive pole quotients. The calculation is equivariant on
orbifold charts. This proves the filtration inclusion.

The complement has affine coarse space and finite stabilizers,
so its algebraic de Rham cohomology in top degree is generated
by global algebraic top forms. Clearing denominators and using
horizontality on the cone expresses these forms by the above
fractions. If $\Phi=\dR F\wedge\psi$ with $\psi$ of weight $h-1$,
then for $h>1$ Cartan's identity gives
\[
 \dR\!\left(\frac{\iota_{\mathcal E}\psi}{F^{h-1}}\right)
 = (h-1)\frac{\iota_{\mathcal E}\Phi}{F^h}
     -\frac{\iota_{\mathcal E}\dR\psi}{F^{h-1}}.
\]
There is no such nonzero polynomial $\psi$ of weight zero
for $m\ge2$. Thus the pole quotients are spanned by the
Jacobian components. The dimensions in \cite[\S4.2]{Dol},
together with the residue sequence for the complement, sum
to the dimension of the primitive group. The spanning
Jacobian bases are therefore independent and the indicated
filtration inclusions are equalities. 
One may now take the separate finite symmetry invariants.

\begin{prop}\label{p:osc}
In the preceding normalization the raw Euler operation sends
type $(N-h,h)$ to type $(N-h-\chi,h-\chi)$ and
\begin{equation}\label{osceuler}
 \mathcal R([\Phi]_{\rm gr})=
 \frac{1}{(2\pi i)^f}\left[
  (\pi_X)_*\Big(\Pi\exp(\Xi-\mathsf QT_0)\wedge e^*\Phi\Big)
                     \right] .
\end{equation}
The right hand side uses the Dolbeault class, or equivalently
its pairing with closed tests of complementary bidegree.
\end{prop}
\begin{proof}
In the bounded Thom integral one can discard the correction to
$\exp(-P)\Phi$ by Stokes' theorem. On $\|s_0\|\leq R$ we have
$2\Re P_e\geq M-R^2$, so the pulled-back primitive and its
derivatives decay faster than any power at infinity.
Next replace the compact Thom form by the Gaussian one.
To justify this step use radial transgression from the Gaussian
to its dilations on $F$ off the zero section, with a cutoff near
zero. The resulting primitive outside the unit disk is bounded
by a polynomial times $\exp(-\|s_0\|^2)$ after pullback, by
integrating the dilations from one to infinity.
The additional factor $\exp(-\Re P_e)$ leaves decay at least
$\exp(-M/2)$, since $|\Re P_e|\le M/2$. Hence the transgression
has no boundary term.

The Gaussian calculation of Lemma~\ref{l:mq}, retaining the cross
term of the norm, now gives the integrand
\[
    (2\pi i)^{-f}\,
       \Pi\exp(\Xi-\mathsf QT_0)\wedge e^*\Phi
                                  \exp(\overline{P_e}).
\]
The series of the last exponential is absolutely integrable term
by term by the same estimate. A term of holomorphic degree $j$
in $\exp(\Xi-\mathsf QT_0)$ has circle weight $j$ before projection.
Indeed $\Xi$ has holomorphic degree and weight one and
$\mathsf QT_0$ has both zero. Projection subtracts weight $f$.
Consequently the power $\overline{P_e}^{\,k}$ can contribute
only if $k=j+h-f$. After integration the holomorphic degree
is $j+N-a\geq N-h-\chi$. Since this holds on the indicated
filtration generators, $\mathcal R$ preserves the Hodge filtration
with the shift $-\chi$. It is real by construction and has total
degree shift $-2\chi$. Conjugation gives the other filtration,
hence the claimed Hodge types. In the lowest indicated
holomorphic degree only $k=0$ remains. This is \eqref{osceuler}.
The expression is Dolbeault closed after projection since
$\mathsf Q\Xi=-\dR P_e$ and $\dR P_e\wedge e^*\Phi=0$.
The same argument with a cutoff as in Lemma~\ref{l:mq} realizes
this coefficient by projection with support.
\end{proof}

\subsection{Ordered cone inputs and odd states}\label{s:odd}
We use the wedge of the duals of the individual cone classes in
the calculation with forms. Here is the conversion if the inputs of
\cite[(2.38)]{KL} are read with the ordinary ordered product of
homology chains. Use $\int\mathrm{PD}(A)\wedge\lambda=\int_A\lambda$.
For two middle-dimensional cones in even-dimensional real ambient
spaces one then has
\[
 \mathrm{PD}(A\times B)=(-1)^{m_A m_B}
                     \mathrm{PD}(A)\boxtimes\mathrm{PD}(B)
\]
by moving the second dual past the first test form. This holds
also with supports. For $o$ odd inputs the scalar is
$\epsilon(o)=(-1)^{\binom o2}$. In a nonzero numerical tensor
$o$ is even, by the degree $N-2\chi$ of the output.
On such lists $\epsilon(o)=(\sqrt{-1})^o$. Thus multiplication
by $\sqrt{-1}$ on the odd space transports the numerical
tensors and the metric. Directly, on a node of parity $p$ the
inverse metric changes by $(-1)^p$, and
\[
 \epsilon(o+2p)(-1)^p=\epsilon(o),\qquad
 \epsilon(o_1+p)\epsilon(o_2+p)(-1)^p=\epsilon(o_1+o_2).
\]
In the second identity both $o_i+p$ must be even for a nonzero
product. Both node types therefore give the identical equation
in the two conventions, with each convention used throughout.
All formulas through the node calculation below are in the
wedge convention. No such replacement by a power of $\sqrt{-1}$
is made for an odd-degree cohomology class.

The normalization of the metric is just as important for even
flags. Our definition uses the triple on the same inputs as
the higher correlators. For example, let $W=x^r+y^r$ and let
$G$ be scalar of order $r$. Write $L_i$ for the lines of
$W=0$. In unscaled cone coordinates the primitive space consists
of vectors with sum zero. On $L_i\times L_j$, $i\ne j$, the
graph equation $Y-IX$ is an isomorphism and contributes $1$.
On $L_i\times L_i$ take the difference as one coordinate. The
cosection annihilates the line direction and on the zero of
the difference the remaining equation is a nonzero multiple
of the conjugate of the $(r-1)$st power of the line coordinate.
The contribution is $1-r$. Here we used the graph model of
Section~\ref{s:kl}, whose spin sign is positive in this example.
Consequently the triple is $-r\sum_i v_iw_i$ on primitive vectors.
Ordinary projective intersection on those unscaled vectors is
$\sum_i v_iw_i$. The two matrices cannot be interchanged while
leaving the higher tensors fixed. No unscaled identification
of the metric with the projective pairing of \cite[(4.27)]{KL}
is needed.

\subsection{An independent Hodge check on the spin space}
For $N\ge2$ write $Q_Z=\PP(P^{-1}(0))$ and take the weighted
resolution with exceptional hypersurface $Q_Z$ as in
\cite[\S3]{CKL}. Let $d_S=\dim S$. The resolution of
$e^{-1}(P^{-1}(0))$ by this base change has dimension
$d_S+a-1$ since $e$ is surjective. Its localized cycle
$\Gamma$ on $S\times Q_Z$ has dimension $d_S+\chi-1$
and hence codimension $N-1-\chi$. For a primitive input $v$
with the cone normalization, \cite[Theorem 5.4, (5.2)]{CKL}
identifies the raw operation on $S$ with
\[
       (p_S)_*\big(\mathrm{cl}(\Gamma)\cup p_Q^*v\big).
\]
The primitive type is $(N-h-1,h-1)$ by the weighted residue
description. Adding $N-1-\chi$ and subtracting $N-2$ in
both entries gives exactly \eqref{eq:broadtype}. This checks
the output grading before the finite stabilization. In
particular a numerical term needs $2h=N$. In rank zero use
the narrow Euler class. In rank one there is no invariant
state.

For the product input, take Thom--Sebastiani on the full
relative cohomologies first, and project to the separate
$G$-invariants at the flags. If $T_1,T_2$ are the two grading
monodromies, the simultaneous eigenvalue-one part contains
all $K_{1,\nu}\otimes K_{2,\nu^{-1}}$ in terms of their
eigenspaces. It may be larger than the product of their
individual eigenvalue-one parts. For example the two Fermat
cubics in three variables have individual dimensions two and
their sum has invariant dimension $22$ for simultaneous
grading. Each copy of $G$ contains $J$, so the separate
projector removes the unwanted summands. This is the
restriction used in \cite[(3.13)]{CKL}. The product of cone
classes in the period comparison has that same restriction.

We emphasize the normalization when comparing the coherent trace
with \eqref{eq:freeproj}. Use $(2\pi i)^{-j}$ on base forms
of bidegree $(j,j)$, so that the algebraic Atiyah class gives
the topological first Chern class. The relative Dolbeault
trace on $\Tot A$ contributes $(2\pi i)^{-a}$ in interleaved
complex orientation. For a balanced list multiply the
algebraic field class by
\begin{equation}\label{balnorm}
                 (-1)^\chi(2\pi i)^{N-h}.
\end{equation}
Indeed $N-h=j+\chi$ and $N-h-j-a=-f$. Thus this convention
gives the signed \eqref{eq:freeproj}. It is intrinsic to the
external list and index and is used on both source evaluations.
At a node the normalized list on the arms has $N$ increased by
$2m$, $h$ increased by $m$ and $\chi$ increased by $m$.
Hence $j$ is unchanged and the ratio of the scalar on the
original list to that on the arms is $(-1)^m(2\pi i)^{-m}$.
At a tail the list and index do not change.

\subsection{The metric in the period normalization}
For one sector of dimension $m$ let $I=\diag(\exp(\pi i q_j))$
and let $F_0$ be its potential. Use the graph cup pairing,
with the second form pulled back by $I$. On grading invariants
one can also use $I^{-1}$. For Jacobian forms $u\,\dR X,v\,\dR X$
of complementary weights the pairing in the above graded
identification is
\begin{equation}\label{graphcup}
 (-1)^{\binom m2}(2\pi i)^m
      \res_{\nabla F_0}\big(u(X)v(IX)\det I\,\dR X\big).
\end{equation}
We use the Grothendieck residue normalized to give one on
the coordinate equations with standard volume form.

To prove this, apply the calculation to the two copies of the
fixed space, over a point, with evaluation the identity and
\[
 \beta=Y-IX,\qquad
 \alpha=\int_0^1\nabla F_0(IX+t\beta)\,\dR t .
\]
Then $\alpha\beta=F_0(X)+F_0(Y)$ and the only common zero is
the origin. The raw Euler number against the two inputs is the
graph cup pairing. Indeed represent each input by a cocycle
dual to a negative thimble, supported in a neighborhood on
which $\Re F_0$ is bounded above and its bounded strips have
compact closure. Such representatives are obtained by taking
cones on compact Milnor cycles over the negative ray, smoothing
the chains in a bounded region and taking their Poincar\'e
duals with support in a small open thickening. They span by
relative duality. On the zeros of $\beta-\lambda\alpha^\dagger$,
$0\leq\lambda\leq1$, the real part of the sum of the two
potentials is nonnegative. On the test supports this bounds
each real part below as well. Thus the localized intersection
stays compact to $\lambda=0$, where it is the oriented graph.
One may use separate relative representatives here because
their product vanishes for $\Re(F_0(X)+F_0(Y))\gg0$ and has the
prescribed product periods.

Now $a=2m$, $f=m$, $h=m$, and $j=0$. With $X$ before $Y$,
the paired top coefficient in \eqref{osceuler} is
$(-1)^{m+\binom m2}\exp(-M)\overline{\dR\beta\wedge\dR\alpha}$,
where blocks denote ordered volume forms. Gaussian integration
therefore gives $(-1)^{\binom m2}(2\pi i)^m$ times the residue
of $u(X)v(Y)\,\dR X\,\dR Y$ for the equations $(\beta,\alpha)$.
Indeed changing to the finite coordinates $(\beta,\alpha)$
off the branch values gives the sum of numerator divided by
holomorphic Jacobian over the fibers. This sum extends across
branch values by the residue integral on a surrounding polycycle.
The map is proper by weighted growth and finite since it is
affine with compact fibers. Radial Gaussian integration takes
the constant term by circle averaging. The sign from ordering
the antiholomorphic block before the holomorphic block is
$(-1)^{\binom{2m}2}=(-1)^m$.
Eliminating $\beta$ gives a further $(-1)^m$ and leaves equations
$\nabla F_0(IX)=-I^{-1}\nabla F_0(X)$. The residue
transformation contributes $(-1)^m\det I$, proving
\eqref{graphcup}.

With the spin normalization of the triple with a unit by the sign
$(-1)^\chi=(-1)^m$, the inverse tensor, in the order
$\dR X\,\dR Y$, is consequently
\begin{equation}\label{invgraph}
 (-1)^{m+\binom m2}(2\pi i)^{-m}
                 \det D\,\det L_{F_0}(DX,Y)\,
                            \dR X\,\dR Y,\qquad D=I ,
\end{equation}
with projection to the invariant parts understood. Here
$L_{F_0}$ is the divided difference matrix of the gradient.
Indeed its determinant gives the residue-dual tensor by
\eqref{bez}. Inverting the matrix of \eqref{graphcup} moves
the inverse rotation to the first factor, where it agrees
with the rotation on grading invariants.

\section{Composition at a node with support}\label{s:node}
\subsection{Replacing a row of equations}
We record the duality calculation that permits more general
symmetries. Let $H,U_0$ be vector bundles of the same rank, $B_0$
perfect in degrees $0,1$, $r_0:B_0\to U_0$, and $L:H\to U_0$.
Given sections $\theta_0,d_0$ of $B_0,H$ with a specified homotopy
$r_0\theta_0\simeq Ld_0$, put
\[
 B_1=\fib r_0,\qquad
 B_2=\fib(B_0\oplus H\xrightarrow{\,Ld-r_0\xi\,}U_0).
\]
The section of $B_1$ on the derived zero of $d_0$ includes the
homotopy just specified.

\begin{lem}\label{l:row}
Let $Z_0$ be the derived zero of $\theta_0$, and let $Z_1$
be the derived zero of the induced section of $B_1$ on
$Z(d_0)$. There is a map $\pi_1:Z_1\to Z_0$.
For a coefficient on $Z_0$, use its pullback on $Z_1$.
Applying the orientation of $B_1$ and the polynomial counit
for $d_0$ gives the orientation for $\theta_0$ with multiplier
$\det L$, in the determinant identification with the new blocks
last. This is an equality of supported morphisms on the
unmatched base after precomposition from $\OO_{Z_0}$.
The map $L$ can be singular and may vary on that base.
\end{lem}
\begin{proof}
It suffices to compare the two maps with source $\OO_{Z_0}$
before inserting the coefficient. Indeed $\pi_1$ is induced
by forgetting the zero of $d_0$ and composing the universal
zero path in $B_1$ with $B_1\to B_0$. Pullback of a coefficient
is precomposition by the algebra map on functions.

Use the universal diagram on $\VV(B_2)$, which carries the
pair of sections and their specified compatibility. It maps
to $\VV(B_0)$. Over its zero section the derived inverse
image $D$ is $\VV(\fib L)$, given on $\VV(H)$ by $K(Ld)$.
The zero of both rows with the compatible zero path is the
zero section of $\VV(B_2)$. Indeed $B_1$ is the fiber of the
projection $B_2\to H$, with the sign of the last relation
changed from $-r_0$ to $r_0$ upon setting $d=0$.
Thus the map to be compared is the augmentation from
$\OO_D$ to the zero section, followed by its counit.

Here are details of the adjunction. View $\VV(B_2)$ in
$\VV(B_0)\times\VV(H)$ using the Koszul equation
$Ld-r_0\xi$. The dual of this finite Koszul algebra is itself
tensored by the inverse determinant shift of the equation.
Consequently finite adjunction replaces the target relative
dualizing line by the relative dualizing line of the product.
The source becomes the zero-section pushforward in $B_0$
of $K(Ld)$ on $\VV(H)$. Adjunction for the zero of $B_0$
removes its relative dualizing line. We are left with maps
from $K(Ld)$ to the dualizing line on $\VV(H)$. Under these
two operations the universal augmentation to zero is the
Koszul map
\[
                 K(Ld)\longrightarrow K(d)
\]
followed by the top projection for $d$. The map is $L^\vee$
on generators. The pullback of the unmatched counit corresponds
to the top projection for $Ld$ with its equation determinant.
This last assertion follows by evaluating the finite dual at
the unit of the row algebra, which extracts the coefficient of
its top generator. The ratio of the two top maps is therefore
$\bigwedge^m L^\vee$ for $m=\rk H$. These are maps of
complexes of vector bundles. They are defined also over the
universal matrix and commute with derived pullback. The
identification of the determinants orders the row and its dual
consistently. The paired form convention will be fixed explicitly
in Lemma~\ref{l:node3}.

For a sign check take $B_0=[G\xrightarrow l H_1]$, and a strict
row $r:G\to U_0$ with $\mathsf Q a_0=r\alpha-Ld_0$. With
$\mathsf Q b_0=d_0$ the last component of the section of
$[G\to H_1\oplus U_0]$ is $a_0+Lb_0$. Its differential is
$r\alpha$. The additional factor in \eqref{finite} for the
unweighted counit is
\[
                     \prod_i(a_0+Lb_0-rc)_i .
\]
The coefficient of the ordered top $b_0$ product on the right
is $\det L$. This convention takes account of the sign of the
last relation in the fiber above. In the general argument
the adjunctions are made over the universal base, so a global
strict representative of $r_0$ is unnecessary. The comparison
takes place with source supported on the unmatched zero and
hence retains the supported class. No quotient by a possibly
vanishing determinant was taken.
\end{proof}

\subsection{Descent before imposing the matching equations}
\label{s:univ}
The sign in the preceding calculation will be compared with
the paired convention of Proposition~\ref{p:paired}. We give
two criteria for checking equality before specialization.

\begin{lem}[Universal descent]\label{l:univ}
Suppose $B_0,H,U_0,r_0$ of Lemma~\ref{l:row} are defined on
a classical base $P$, possibly nonreduced. Work over the
total space $\mathcal L$ of $\operatorname{Hom}(H,U_0)$
with universal matrix $L$. On $\VV(B_2)$ let $D$ be the
derived inverse image of the zero of $B_0$. Consider arrows
from $\OO_D$ to the relative dualizing line of
$\VV(B_2)/\mathcal L$, allowing common invertible coefficients.
\begin{enumerate}
\item Equality can be tested in local bundle frames. It then
pulls back to prescribed sections, matrices and compatibility
homotopies over derived bases.
\item If one arrow factors through the augmentation to the
zero section of $B_2$ and the other has a factor $\det L$ in
the indicated determinant lines, it suffices to compare them
where the universal $L$ is invertible.
\end{enumerate}
\end{lem}
\begin{proof}
By the two adjunctions of Lemma~\ref{l:row}, the relative mapping
complex is the direct image from $\VV(H)$ to $\mathcal L$ of
\[
 \RR\mathcal Hom\big(K(Ld),\det H^\vee[m]\big)
 \simeq K(Ld)\otimes\det U_0\otimes\det H^\vee .
\]
Here $d$ is the tautological vector, independent of $L$.
The case $m=0$ is immediate. In frames, first work over $\C$
and put
\[
 A=\C[L_{ij},d_j]/((Ld)_1,\ldots,(Ld)_m),\qquad
 I_d=(d_1,\ldots,d_m),\qquad \Delta_L=\det L .
\]
Over $d\ne0$ the incidence scheme is a vector bundle of rank
$m(m-1)$ on $\mathbb A^m-\{0\}$. Its closure $C_{\rm ker}$ has dimension
$m^2$. The other component $C_{\rm z}$ given by $d=0$ has the same
dimension and contains the locus of invertible matrices. These
two components exhaust the zero scheme set-theoretically.
The ideal has height $m$ in a polynomial ring and is generated
by $m$ elements, hence the Koszul complex resolves $A$.
The quotient is Cohen--Macaulay and is smooth at the generic
point of each component, using $d\ne0$ on $C_{\rm ker}$ and
$\Delta_L\ne0$ on $C_{\rm z}$. It is therefore reduced.

The resolution stays exact in negative degrees after tensoring
over $\C$ with the local rings of $P$. Since $\VV(H)\to\mathcal L$
is affine, the relative mapping complex is a sheaf in degree
zero. Degree-zero sections thus satisfy ordinary descent, with
no negative cohomology contributing higher overlap data.

For the second assertion we claim
\begin{equation}\label{incidence-ann}
 \operatorname{Ann}_A(I_d)=(\Delta_L),\qquad
 \operatorname{Ann}_A(\Delta_L)=I_d .
\end{equation}
Indeed $\Delta_L d=0$ by the adjugate identity. A function
annihilating $I_d$ vanishes on $C_{\rm ker}$. Its restriction to $C_{\rm z}$
vanishes at every singular $L$, since $(L,sv)$ with
$0\ne v\in\ker L$ specializes at $s=0$ to $(L,0)$. Thus the
restriction is $\Delta_L h(L)$ by irreducibility of the generic
determinant. This polynomial vanishes on $C_{\rm ker}$ as well. Equality
on the two components gives equality in $A$ by reducedness.
A function killing $\Delta_L$ vanishes on the dense invertible
open of $C_{\rm z}$, so it lies in $I_d$. This proves
\eqref{incidence-ann}. In particular restriction identifies
$\operatorname{Ann}_A(I_d)$ with $\Delta_L\C[L_{ij}]$ on $C_{\rm z}$,
and is injective on that module even after inverting $\Delta_L$
in the target. These kernel and injection statements persist
under scalar extension over the field, including to a nonreduced
classical base.

The arrow through the augmentation is killed by every $d_j$,
since those coordinates pull back to zero on the zero section.
The other arrow is killed by the same coordinates by
\eqref{incidence-ann}. Their difference therefore lies in the
module on which restriction is injective. This proves the second
assertion.

Finally pull back the equality of the original arrows, using the
universal compatibility to specify the map into $\VV(B_2)$.
The polynomial Koszul complexes, finite exterior duality and
zero-section maps commute with derived pullback. This avoids
any base-change assertion for an unbounded internal Hom.
\end{proof}

Both qualifications in the second criterion matter. Even in rank
one the class of $d$ in $\C[L,d]/(Ld)$ vanishes where $L$ is
invertible but is nonzero. Also, after specializing to $L=0$
the complex $K(Ld)$ retains every exterior term. We make the
comparison on the universal space before imposing the sections.

\subsection{Which homotopy is supplied by the curve?}
Let $F=W_\gamma$ on a fixed space of dimension $m$.
Choose opposite residue frames, with
$\rho_i=\exp(\pi\sqrt{-1}\,q_i)$ and a relative phase
$\lambda$. The field on the middle three-pointed component
has coarse degree zero in each fixed direction and degree
$-1$ in each nonfixed direction. The same is true of its
multiplier. Trivialize $\tw$ on that component by continuing
the inside frame. Relative to the outside frame its two
values at $\infty$ and $1$ are $1,w=\exp(t)$. Thus the
constant fields and the constant multipliers are eliminated by
the two equations
\begin{equation}\label{rows}
       Y=DX,\qquad v_Y=D'v_X,\qquad
       D=\rho\lambda w^{-q},\qquad D'=wD .
\end{equation}
Here products are diagonal. The multiplier potential satisfies
\[
  W'_\gamma(X)v_X+W'_\gamma(DX)D'v_X=0 .
\]
The second equation in the dual residue frame is therefore
$\xi_X+D'\xi_Y=0$. The normalization of $U$ is the fiber of
$d_0=Y-DX$ and that of $B$ is the fiber of this residue row.
This follows from the normalization sequence for each line,
taking invariants of its node fiber. The invariant functor is
exact. The elimination of the constant on the middle component
is a split cancellation, since the value at $\infty$ has
coefficient one after the constant choice of frame. There is
no determinant depending on $w$ from this cancellation. The
row in the dual frame is essential for the determinant
identification in \eqref{eq:freeB}.

Weighted homogeneity gives $F(DX)=-w^{-1}F(X)$ and
$F'(DX)=-(D')^{-1}F'(X)$. The value row is $d_0=Y-DX$.
In the residue-dual frame the gradient row is
\[
 F'(X)+D' F'(Y)=D' L_F(DX,Y)(Y-DX)
\]
where
$L_F(Z,Y)=\int_0^1{\rm Hess}(F)(Z+u(Y-Z))\,du$ is polynomial.
The comparison of gradient evaluations on the value fiber is
induced by applying $F'$ to the matching path. To see the
homotopy explicitly, write $\mathsf Q b_0=Y-DX$ in that
fiber. With the simplex differential included, a closed path
from $DX$ to $Y$ is the vector
\[
    DX+u(Y-DX)+\dR u\,b_0 .
\]
Its image under $F'$ has $\dR u$ coefficient
${\rm Hess}(F)(DX+u(Y-DX))\,b_0$.
Integration gives exactly $L_F(DX,Y)b_0$. The space of paths
here is modeled by the homotopy fiber of a difference of maps
of linear complexes. Its tautological degree $-1$ coordinate
is the integration of the path. The affine path just written
is the inverse model, by the contraction of polynomial forms
on the interval relative to the endpoints onto the integral
of the one-form. Thus applying a nonlinear polynomial to the
path has the indicated primitive. Any homotopies in the arm
evaluations occur in $a_0$ of Lemma~\ref{l:row}. They are
defined before matching.

\subsection{Naturality on the fixed nodal family}
\begin{prop}\label{p:natres}
After removing the source normal rows and using the section
that undoes the motion of $x$, the class \eqref{loopclass} on
the matched derived zero is the pullback of the sum of the
classes on the arms. The assertion holds over the full
third neighborhood, equivariantly for the changes of
rigidification. It holds for both types of bridge and for a tail.
\end{prop}
\begin{proof}
Work over the ordered fixed stratum $P$ with its nilpotent
parameter. Let $\nu$ be partial normalization at the distinguished
nodes, leaving all other nodes intact. Write $C_\alpha$ for its
pieces and $\Sigma_\alpha$ for their old marks and new flags.
There are natural maps
\begin{equation}\label{branch-map}
 \mathbb L_{C/P}\longrightarrow
      \nu_*\bigo_\alpha\mathbb L_{C_\alpha/P},\qquad
 \nu^*K|_{C_\alpha}=\omega_{C_\alpha/P}(\Sigma_\alpha).
\end{equation}
Here $\Sigma_\alpha$ excludes the ordinary $x$.
At $uv=0$ the map on the two-term cotangent presentation
takes the two differentials to their own branches and kills
the relation homotopy and the torsion $u\,\dR v=-v\,\dR u$.
Taking root invariants is exact. This gives the map of
relative forms on the whole family by functoriality of the
cotangent complex, without a choice of local coordinates.

We identify the projection on the source used in the residue.
The dual of \eqref{branch-map}, after tensoring the form map
by $K_t$ and applying relative duality, includes in $E_t$
the complexes of branch vector fields tangent to the flags.
For example the branch generators $u\partial_u,v\partial_v$
extend by zero on the opposite branches. On the dualizing lines
the duality trace uses the natural inclusion of the regular
branch differentials in the differentials with opposite residues.
This follows also by dualizing the normalization exact sequence.
With vanishing at $x$ imposed, the quotient consists of the
independent smoothing lines, since the cokernel of the local tangent
differential $(a,b)\mapsto va+ub$ is the node fiber.
Removing these quotients gives the tangential part of $D_t$
used in Section~\ref{s:audit}. Without vanishing at $x$ the
middle component has a single tangent section, with evaluation
an isomorphism to $T_x\otimes\tw_x$. Thus the inclusion for $E_t$
is the inclusion of the arm complexes together with this
line shifted by one. Its evaluation splitting is exactly the
undoing field $a(1-z)\partial_z$ used in the residue. This
identifies the projection including the polynomial variable
specialized to $a=1$.

It remains to prove the equality on the derived zero with its
path. Let $Y_C$ be the field space on $C$ and $Y_N$ the
product of field spaces on the normalization, over $P$.
Denote the restriction by $r_Y$, and write $r_B$ for
restriction of the gradient targets. The square of sections
\[
\begin{array}{ccc}
 Y_C &\xrightarrow{\ \theta_C\ }&\VV(B_C)\\
 \downarrow r_Y &&\downarrow r_B\\
 Y_N &\xrightarrow{\ \theta_N\ }&\VV(B_N)
\end{array}
\]
is obtained by applying restriction to the polynomial map
of bundles $W'$. Its commutativity homotopy is part of this
construction. It induces $r_Z$ on the derived zeros. In
particular the image of the tautological zero path of
$\theta_C$, concatenated with the square homotopy, is the
pullback of the tautological zero path of $\theta_N$.
This assertion is precisely the mapping property of the
homotopy fiber, applied to the square and its zero sections.

For the second path, use the total space of the bundles of
$\phi,\xi$ on $C$. The relative form \eqref{gauss} there
and its zero on the graph form a single diagram. Indeed the
restriction to the graph is the differential of the polynomial
$W-\sum q_j\phi_jW_j$, identically zero. Pull this diagram
back to the normalized curve and apply \eqref{branch-map}.
It is the diagram constructed on that curve, since the
universal derivation commutes with pullback to relative
differentials and the polynomial identity pulls back as the
same identity. More explicitly, evaluation of a restricted
universal section is the restriction of evaluation by the
unit and counit for sections. Applying this to the form, to
the graph map, and to the zero of the restricted form gives
a map of the triangles
$\OO\to B\to\operatorname{cofib}(\theta)$ and their maps
to the projected source cotangent complex. In particular the
square homotopy used here is the one in the preceding paragraph.
It occurs on both paths and cancels in their difference.
This proves equality of the two cofiber maps after projection
and hence equality of the loops. The construction uses only
restriction, evaluation and relative differentiation, with no
choice of a primitive after normalization.

One can express the descent here using the category of arrows
of quasi-coherent complexes. Pull the diagram of the two
sections and their graphs to $Y_C$ first. After projection,
the target of the pairing is the same complex $E_{\rm tan}^\vee$
for the two arrows, where $E_{\rm tan}$ denotes the arm
complexes and the shifted middle line above. Restriction of
the relative form gives a morphism of arrows from
$(\OO\xrightarrow{\theta_C}B_C)$ to
$(\OO\xrightarrow{r_Y^*\theta_N}r_Y^*B_N)$ over
$(0\to E_{\rm tan}^\vee)$. The compatibility on the left
vertex is the restriction of the polynomial zero, including
its homotopy as just described. The cofiber functor takes
this single diagram to the desired commutative triangle.
Pullback to the zero spaces and restriction to the universal
shifted summands commute with that triangle by naturality of
the zero paths. These are operations on the diagram on the
base itself. In particular descent does not require that the
Koszul models for the two matching equations be chosen
strictly compatibly on an atlas.

The middle component contributes zero to the projected loop.
Its fixed bundles are constant in compatible logarithmic frames
and its moving directions of degree $-1$ are acyclic.
The evaluation of the universal section in each fixed direction
is constant on the curve in those frames. The restriction of
the entire relative form on these sections is therefore zero,
including its value on the undoing field. The zero on the
gradient is the same strict zero on this model. The frame
on the arms is the outside frame. Thus only the ordinary
arm diagrams remain. This proof is internal to the family
over $P$. It commutes with relabelling, the finite changes of
frame and derived base change on $P$.
\end{proof}

On the bridge, after eliminating the constants, the map
$r_Z$ of the proposition to the arm zeros is precisely $\pi_1$
of Lemma~\ref{l:row}. In fact value matching cuts out the
field space as $Z(d_0)$, and the homotopy for the gradient
row is the image of the matching path computed above.
Consequently one may insert $\exp(\zeta)$ on the unmatched
zero before applying the untwisted comparison of counits.
This step would not follow from equality of the two differential
pairings after forgetting their homotopies.

Apply Lemma~\ref{l:row} with $L=D'L_F(DX,Y)$. The polynomial
counit now leaves the unmatched orientation with multiplier
\begin{equation}\label{detnode}
             \det D'\,\det L_F(DX,Y).
\end{equation}
This remaining trace factors through the derived zero of the
unmatched gradient on the arms by \eqref{or}. Each component
of $F'(X)$ and $F'(Y)$ is nullhomotopic there by evaluation
of the universal nullhomotopy, so we can work modulo both
Jacobian ideals. Set-theoretic support at the origin alone
would not suffice.
For a basis $f_a$ of $\Jac(F)$ and its Grothendieck residue dual $f^a$, the divided-difference identity is
\begin{equation}
        \det L_F(Z,Y)=\sum_a f_a(Z)f^a(Y)
                   \quad\bmod (F'(Z),F'(Y)).             \label{bez}
\end{equation}
For example, take the residue in $Y$ after multiplying by
$g(Y)$ and regarding $Z$ as a point of the critical algebra.
The transformation rule for complete-intersection residues,
with $F'(Y)=L_F(Z,Y)(Y-Z)$ in this algebra, gives $g(Z)$.
The rule follows by the same top Koszul map as in
Lemma~\ref{l:row} and applies over the finite coefficient algebra.
Perfectness of the residue pairing gives \eqref{bez}.
Choose the $f_a$ homogeneous in both weight and character.
For $h_a=\wt(f_a\,dX)$, the product
$\det D'\, f_a(DX)$ depends on $\lambda$ by the character of
$f_a\,dX$ and on $w$ by $w^{m-h_a}$. The rotation $\rho$ is fixed.
If a character singles out a weight, its Fourier component is thus
obtained by multiplying the entire ordinary component by this power.
The polynomial identity is valid over $\C[t]/(t^4)$.
For a character with several weights the separate Jacobian
summands still carry their indicated factors.
\subsection{The other frame factors}
On the rational component use $dz/(1-z)$ as logarithmic frame.
In residue frames the spin line of character $\theta$ at $1$ has
coarse sheaf $\OO$ for $\theta=0$, and $\OO(-[\infty])$ otherwise.
Indeed on the cover $u^o=1-z$ the invariant generator is $u^{o\theta}$
and the other generator is $u^{o\theta}/z$ in the nontrivial case.
The ratio of the local spin frame at $x$ to the log invariant frame
is $(1-z)^{q-\theta}$ up to a constant. Its logarithmic derivative
is $\theta-q$. In comparing the monomial determinant frames to
cohomology, each coarse line has unit ratio in its affine frame.
For $\OO$ the constant section is the first column. The remaining
columns, or all columns for $\OO(-[\infty])$, map into the principal
parts for the negative divisor by multiplying $z^i$ by $\exp(ht/z)$.
The matrix in the quotient by the two charts is triangular with
diagonal one. This is the computation in \cite[Lemma 9.1]{T}.
The norm ratio for the two twists is consequently
$w^{((1-q)-(-q))(\theta-q)}=w^{\theta-q}$.
The source adds $w^{-1}$. For a nonfixed variable there are no
matching values. The following computation treats the fixed ones.

\begin{lem}\label{lem:pivot}
In addition to the disc contribution $w^{\sum(\theta_j-q_j)}$
and the source contribution $w^{-1}$, the field factors on a
tail with old state of weight $h$ give $w^h$. On a bridge
there is no further pivot factor multiplying \eqref{detnode}.
\end{lem}
\begin{proof}
Consider a fixed coordinate at the node. The two constant
rotations, one relating the two residues on the tail and the
other relating the two residues at its node, compose to an
element of $G$. Indeed each is in $\rho G$, up to inversion,
and $\rho^2=J\in G$. They act trivially on the invariant
state, including its volume. For a twist exponent $k$ the tail
has one middle
constant $c$ and matching equation $w^k c-y=0$, with $y$ the
arm value. The determinant of the two-term block with
differential $w^k$ sends the ordered ratio of column and
row frames to $w^k$ because the image of the column is
$w^k$ times the row frame. The arm graph is obtained by
$c=w^{-k}y$. The two effects are distinct.

Taking $k=1-q$ for $M$ and $k=-q$ for $U$ gives
$w^{1-q}/w^{-q}=w$ in $R_{\fl}$. For the volume in
\eqref{eq:freeB} use the map from $M$ to the old flag,
which on the arm coordinate is $w^{q-1}$. To see the direction
of this power, the triangle for $M_-$ gives
$\det M=\det M_-\otimes\det V$. For an old evaluation
which is the composite of the arm evaluation with a matrix
$A$, the induced map from $\det M$ to the displayed product
is multiplied by $\det A$. Thus the volume consumes this
factor with its indicated sign of the exponent. The polynomial
of the old state is evaluated at $w^q y$. With $m$ fixed
variables the three factors give
\begin{equation}\label{tailpivot}
 w^m\ \prod_{j\ {\rm fixed}}w^{q_j-1}\
        w^{h-\sum_{j\ {\rm fixed}}q_j}=w^h .
\end{equation}
In particular the first factor cannot be absorbed in the
inverse change of coordinates in the second factor.
One can equivalently impose vanishing of variations at the
old flag first. This removes the constant for $M$ and leaves
the $w^{-q}$ pivot in the denominator for $U$, giving $w^q$
per fixed variable before evaluating the polynomial.

On a bridge one eliminates by the equation at $\infty$, whose
pivot is one for each twist. The remaining value and variation
rows are $Y-DX$ and $v_Y-D'v_X$ with identity pivot on the
second arm. In particular, changing the two frames of flag
variations to $v_X,v_Y-D'v_X$ has determinant one. The bundle
of matched variations vanishing at the old flags, modulo
variations vanishing also at both new flags, is the first
variation space in the frame $v_X$. Its dual gives the
residue row $\xi_X+D'\xi_Y$ with no further determinant.
This verifies the coefficient-line identification in the
bridge calculation for the entire thickening.
\end{proof}

\section{The weighted node and the general cosection theory}\label{s:kl}

\subsection{Calibration before taking a contraction}\label{s:graph}
Work with \eqref{eq:freeproj} and multiply by $(-1)^\chi$
at the end. Put $F_0=W|_{\Fix(\gamma)}$, $m=\dim\Fix(\gamma)$.
We use $X,Y$ for the two evaluation vectors in this subsection.
Set $D_0=\rho\lambda$ where $\rho_i=\exp(\pi i q_i)$
and $\lambda\in G$ denotes a relative frame. At $w=1$ write
\[
 d=Y-D_0X,\qquad
 P_0=\int_0^1 F_0'(D_0X+u d)\,du.
\]
Then $P_0d=F_0(X)+F_0(Y)$.

On the rational curve with these two inverse sectors and the
unit all moving lines have coarse degree $-1$ and the fixed
lines degree zero. A section on the fixed block is determined
by $X$ and obeys $Y=D_0 X$, by opposite logarithmic residues.
Thus one may take the two-term resolution with domain the two
evaluations, linear equation $d$, and cosection $P_0$. On the
kernel the latter is the gradient at $Y$ in the residue frame.
Alternatively the two equations $\alpha d=P_0d$ imply that
the difference is a Koszul syzygy since $d$ is regular.
The linear interpolation does not alter the relative Euler
class. In the remaining coordinates there is no contribution.
The index $\chi$ of the two-term resolution is $m$. This
explains why the normalized unit pairing is $(-1)^m$ times
the raw graph integral. In particular the inverse metric used
in the equation is determined by this test with two arbitrary
insertions, independently of the family to which a node will
be attached.

\begin{lem}\label{l:node3}
For even total old evaluation dimension, use the free
evaluation calculation of Section~\ref{s:zero}
and the supported change of row of Lemma~\ref{l:row}.
After removal of the disc and source factors the bridge inserts
the tensor on the normalization given in the order $X,Y$ by
\begin{equation}\label{eq:nodeweighted}
 \frac{(-1)^{m+\binom m2}}{(2\pi i)^m}
 \det D'\,\det L_{F_0}(DX,Y)\,dX\,dY,
 \qquad D=D_0w^{-q},\quad D'=D_0w^{1-q}.
\end{equation}
Here $w^{\pm q}$ denotes the diagonal matrix of powers. Averaging
over the relative frames gives the normalized inverse tensor
with multiplier $w^{m-h_a}$ on the first leg.
\end{lem}

\subsection{Compatibility of the two supported traces}
\label{s:global}
Keep the ordering $X,Y$. Use subscripts $C$ for the matched
curve after elimination on the middle component and $N$ for
its normalization on the arms. Write $H$ for the difference
space of the values at $Y$ and $K_0$ for the space of common
variations in the first frame. Both have dimension $m$.
The normalization triangles are
\begin{equation}\label{threetriangles}
\begin{array}{ccccc}
 U_C&\longrightarrow&U_N&\longrightarrow&H\\
 M_{-,N}&\longrightarrow&M_{-,C}&\longrightarrow&K_0\\
 B_C&\longrightarrow&B_N&\longrightarrow&K_0^\vee .
\end{array}
\end{equation}
In the second row $M_{-,N}$ vanishes at all old and new
flags. The matched space allows variations $(v_X,D'v_X)$ at
the two new flags. Taking the shifted dual gives the last row.
In the first row the difference is $Y-DX$. These are
the two different graphs of \eqref{rows}. For
$\Delta=\omega_B\omega_U^{-1}$ the quotient
$\Delta_C\Delta_N^{-1}$ has shift zero and underlying line
$\det K_0^\vee\otimes\det H^\vee$, the line of
$\det(L:H\to K_0^\vee)$. The order in its conversion to
a two-flag volume matters.

Write $\mathfrak t$ for the algebraic orientation followed
by the field trace, with the volumes in
Proposition~\ref{p:paired}. We omit the common old volume
from the notation. We have removed the middle disc and
source factors, and have not yet multiplied by
\eqref{balnorm}. A volume on the right below means contraction
of the new evaluation determinant, with multiplication by its
coefficient on the unmatched zero. The notation $\mathfrak t_N$
includes projection onto the required weight after this
multiplication.

\begin{prop}[Global comparison]\label{p:global}
Suppose the old evaluation dimension is even.
On the ordered bridge stratum, over the whole truncated base,
let $u$ be an input from the unmatched zero, with any perfect
base coefficients. In the order of \eqref{threetriangles},
\begin{equation}\label{globeq}
 \mathfrak t_C(\pi_1^*u)=(-1)^{\binom m2}
       \mathfrak t_N\big(u\,\det L\,\dR X\,\dR Y\big),
 \qquad L=D'L_{F_0}(DX,Y).
\end{equation}
This is induced by an equality of arrows precomposed from
the unmatched zero, before integration on the spin space. It
applies when the normalization is disconnected as well.
\end{prop}
\begin{proof}
\emph{Reduction to a universal adjoint.}
On the unmatched field space the first operation is pullback
to the zero of the value row $d$, followed by the orientation
of $B_C$ and the finite counit for $d$. Equivalently one
can take the orientation first and apply the field trace on
the matched space. In a field presentation the two finite
extensions have algebras $D_{\rm fld}$ and
$D_{\rm fld}[b_0]$, $\mathsf Q b_0=d$. For a dualizing
module $W_A$ on the free field bundle their coinduction
isomorphism is
\[
 \operatorname{Hom}_{D_{\rm fld}}
  \big(D_{\rm fld}[b_0],\operatorname{Hom}_{\OO_X}
                    (D_{\rm fld},W_A)\big)
   \simeq\operatorname{Hom}_{\OO_X}(D_{\rm fld}[b_0],W_A).
\]
Here $X$ in $\OO_X$ denotes the total field bundle.
The counit on the left is restriction of the functional
on the right along $D_{\rm fld}\to D_{\rm fld}[b_0]$.
Evaluation at the remaining unit gives evaluation at the
single unit on the right. This is an identity of maps of
complexes by adjunction. It commutes with the localization
complexes on the polynomial bundle. Lemma~\ref{l:trace}
then identifies the two field traces, since the isomorphism
takes the composite of zero-section maps to the zero-section
map. These statements are equivariant with all the weights
of the rows included.

More explicitly, after precomposition the diagram of
algebraic arrows to compare over the unmatched field space is
\[
\begin{array}{ccc}
 \OO_{Z_0}&\longrightarrow& i_{d*}\OO_{Z_1}\\
 \big\downarrow{\epsilon_{B_N}} &&
           \big\downarrow{i_{d*}\epsilon_{B_C}}\\
 \omega_{B_N}& & i_{d*}i_d^*\omega_{B_C}\\
 \big\downarrow{\det L} && \big\downarrow{\mathrm{counit}_d}\\
 \omega_{B_N}\otimes\det K_0^\vee\otimes\det H^\vee
    &\longleftarrow&\omega_{B_C}\otimes\det H^\vee[m].
\end{array}
\]
Here $i_d$ is the derived zero of $d$, the notation suppresses
pushforwards of the two gradient zeros, and the bottom
isomorphism uses the last triangle of \eqref{threetriangles}.
The left lower arrow multiplies by a section of the indicated
line. Lemma~\ref{l:row} gives the diagram in its ordered
row determinants. Our task is to compute the conversion of
this same diagram to the two paired conventions after
factoring out $\omega_{U_N}$. In particular the right lower
arrow is a polynomial counit even when $d$ is a dependent row.

Take $B_0=B_N$, $U_0=K_0^\vee$ and first leave $L,d$ and
their compatibility with the section universal as in
Lemma~\ref{l:univ}. The two maps to compare are the counits
in Lemma~\ref{l:row}, with their targets identified by
\eqref{threetriangles} and Proposition~\ref{p:paired}.
Proposition~\ref{p:paired} identifies the paired operation by
adjunction before substitution of the gradient. Thus we can
compare the universal adjoints in frames. Both tests of
Lemma~\ref{l:univ} apply. Indeed the matched arrow factors
through the universal zero section, while the unmatched arrow
contains $\det L$. In particular a calculation with invertible
universal $L$ would determine the comparison everywhere.
We keep the matrix arbitrary in order to display the sign.

To test the adjoints one may retain the finite dual on the
old equation variables and evaluate it on \emph{all} arguments.
To justify this test, fix determinant frames and tensor the
two universal arrows by an auxiliary exterior algebra in the
old $b$ variables with zero differential. Its augmentation
retracts this extension. The top pairing identifies the algebra
with its finite dual up to the determinant shift. By the
top-coefficient calculation in Proposition~\ref{p:paired}, the
line convention is independent of the old equation differential.
Thus equality of these coinduced maps implies equality of the
original arrows. This test takes place before integration.

\emph{A simultaneous presentation.}
Choose on the arms $[A\to F]$ with surjective joint evaluation.
Let $E$ be the kernel of this evaluation and let $V_o$ denote
the old flag space. In frames write
\[
      A=E\oplus V_o\oplus V_X\oplus V_Y.
\]
The matched field complex has the additional equation $d$
and hence $m$ new exterior generators $b_0$. Its variation
complex has the additional equation $v_Y-D'v_X$. Use coordinates
$v_X,v_Y-D'v_X$ for the last two blocks of variations and
$X,Y-DX$ for the values. Both triangular changes have
determinant one. After the old vanishing is imposed, the
shifted dual in the matched model has differential
\begin{equation}\label{addedrows}
   \begin{pmatrix}
       l&0\\
       r&0\\
       h_0&1
   \end{pmatrix}
 : F^\vee\oplus H_{\rm var}^\vee
       \longrightarrow E^\vee\oplus K_0^\vee\oplus H_{\rm var}^\vee .
\end{equation}
Here $H_{\rm var}$ uses the second variation frame, the
same ordered frame as $H$. The first column is the transpose
of the differential on the arms in these coordinates.
In particular $r$ is the connecting map for the common
variation, transposed. To check its identification with
the residue row, free the two new variations in the
normalization sequence with the old flags still zero.
The boundary sends a flag vector to the differential of a
lift. Duality is evaluation of a differential against that
vector by the sum of its residues. Restricting the variations
to $(v_X,D'v_X)$ gives $\xi_X+D'\xi_Y$, as claimed.
A change of lift adds a multiple of the first row. The last
column and row become an identity summand by a triangular
column operation. Their cancellation is the equivalence to
the fiber model for $B_C$ in the third triangle.

\emph{Calculation on the universal resolution.}
Write $(\xi,p)$ for the universal section of $B_N$.
Choose the sign of the extra generator $a_0$ so that
$\mathsf Q a_0=r\xi-Ld$. After adjoining $b_0$ the section of
the middle row of \eqref{addedrows} is $a_0+Lb_0$.
Lift it across the identity summand by taking the last
degree-zero coordinate to be $-h_0\xi$ and the last
degree-one component to be zero. This is the zero lift in
the split contractible column. Thus the three groups of
primed generators in \eqref{pairedformula} are
\begin{equation}\label{primedrows}
            p-lc,\qquad a_0+Lb_0-rc,\qquad -h_0c-c_0 .
\end{equation}
The new $c_0$ resolves the last degree-zero coordinate.
Indeed $\mathsf Q c_0=-h_0\xi$, so the final primed
generators are closed. In fact replacing $c_0$ by $c_0+h_0 c$ exhibits the added
pair with differential $\mathsf Q y_{\rm last}=-(c_0+h_0c)$.
The old $c,y$ map to the old $c,y$ because the first group of primed generators is unchanged.
This is the map induced on the resolutions by forgetting
the extra zero path. In particular an input from the
unmatched zero contains neither $b_0$ nor $c_0$.
The comparison concerns these inputs only.

Test the coinduced map of \eqref{keepdual} on an arbitrary
argument from the old field algebra. By transitivity this
is exactly the restriction of the functional for the two
equation blocks. In projecting the new pairs the last group
of \eqref{primedrows} must supply all $-c_0$'s. The middle
group must then supply all $Lb_0$'s. The old factor remains
unchanged. In particular no term involving $a_0$ survives.
The top coefficient in order $b_{0,1}c_{0,1}\cdots
b_{0,m}c_{0,m}$ of the two new blocks of primed generators
is
\[
                   (-1)^{m+\binom m2}\det L .
\]
There is also the sign of the vertical symbols in $T_E$.
For $k$ rows their sign when the volume is moved to the
left is $(-1)^{k(k+1)/2}$. The variation kernel rank changes
from $e_0$ to $e_0+2m$, so their ratio is $(-1)^m$.
Equivalently the two added groups of vertical factors are
$\prod_i(-\dR X_i(Lb_0)_i)$ and
$\prod_i(\dR d_i\,c_{0,i})$. Their paired coefficient is
$(-1)^{\binom m2}\det L\,\dR X\,\dR d$.
Moving the $2m$ forms through the old volume and the $2m$
generators through the old paired symbols costs no sign.
Here $\dR X\,\dR d=\dR X\,\dR Y$ designates the ordered
determinant of the value frames. No differentiation of a
base parameter is involved. This gives precisely the sign
and line of \eqref{globeq}.

For clarity, the computation uses independent variables in
the universal Koszul algebra. Symbols $\dR X,\dR d$ there
generate the two determinant blocks. Their definition requires
no map of differential forms to the spin family.
The old input and the argument of the functional are arbitrary,
so \eqref{keepdual} identifies this computation with equality
of the adjoints. In particular one has compared maps before
applying the old exterior counit. By Lemma~\ref{l:univ} the
comparison descends on the matrix base. Changes of frames act
on $\det L$ by the quotient of the two determinants, and
\eqref{threetriangles} gives the inverse change on its volume
argument. Thus this is also the equivariant comparison for
changes of rigidification.

\emph{Return to the spin family.}
Substitute the sections and homotopy of Section~\ref{s:node},
including the polynomial image of the value path. This
is derived pullback of the equality just established.
The assertion about the input is supplied by
Proposition~\ref{p:natres}. Alternatively, at $w=1$ one may
check the row explicitly. In coordinates $X,d$ let
$S_N=\alpha^t b$ be the arm primitive. Then
\[
 r=(\partial_X\beta)^t,\quad
 a_0=-(\partial_X\alpha)^t b,\quad
 \mathsf Qa_0=r\alpha-Ld,\quad
 -\partial_X(S_N-P_0^t b_0)=a_0+Lb_0 .
\]
Indeed $(\partial_X P_0)^t=D_0L_{F_0}(D_0X,Y)$ at fixed $d$.
A change of lift by $s:V_X\to E$ changes $a_0-rc$ by
$s^t(p-lc)$. This check explains why the scalar potential
identity by itself would not specify the required path.
We used the actual path for the pullback over the thickening.

After the geometric pullback the common source $\OO_{Z_0}$
is supported on the zero fields. For any target $W$ the natural
map
\[
 \operatorname{Map}(\OO_{Z_0},\mathcal H_0 W)
             \longrightarrow \operatorname{Map}(\OO_{Z_0},W)
\]
is therefore an equivalence by support adjunction. Use this
equivalence before precomposing by the unit on the whole field
space. The equality then holds with support, and the finite
and polynomial traces apply in the order established above. The construction
is over the ordered stratum itself. It works on the direct sum
of disconnected arms, with the ordered signs when redistributing
the flag volumes. This proves \eqref{globeq}.
\end{proof}

\begin{proof}[Proof of Lemma~\ref{l:node3}]
By Proposition~\ref{p:global} the extra algebraic tensor is
$(-1)^{\binom m2}\det L$ times the two-flag volume. Passing
from the unmatched list to the matched one decreases the
index by $m$. The ratio of \eqref{balnorm} on the two lists
is $(-1)^m(2\pi i)^{-m}$. This gives \eqref{eq:nodeweighted}.

Finally \eqref{bez} writes this tensor in a homogeneous
residue-dual basis. The coefficient on its first leg relative
to $w=1$ is $w^{m-h_a}$ since the volume of the variation
supplies $\det D'$ while the polynomial is evaluated on
$DX$. The average over $\lambda$ projects onto the $G$-invariants.
At $w=1$ the resulting tensor is the inverse of the unit pairing
by the graph calculation in Section~\ref{s:graph} and
the period computation in Section~\ref{s:period}. This identifies every homogeneous
summand, also when a symmetry character contains several
different weights.
\end{proof}

\subsection{The second equation}
\begin{thm}[All-genus Virasoro equations for the cosection theory]\label{t:kl}
For every nondegenerate pair $(W,G)$ as in Section~\ref{s:intro},
let $\cA$ be the descendant potential of $\Omega$ in \eqref{norm}.
Use the Hodge splitting on the invariant states and the metric
$\eta(v,w)=\Omega_{0,3}(\one,v,w)$. Then
\[
             L_k\cA=0\qquad(k\ge-1)
\]
for the operators \eqref{op}. In particular, writing $R=R_2$,
the second equation on a stable old list $A$ is
\begin{align}
 R(s)\ang{A,\tau_3(\one)}_g
 ={}&\sum_l R(m_l+b_l)\ang{A^{l,+2}}_g\notag\\
   &+\sum_{a,b} b_a(1-b_a)(2-b_a)\eta^{ab}
                         \mathcal N^{a,b}_{0,1}(A).
 \label{eq:second}
\end{align}
There is no
invertibility or semisimplicity assumption. The same conclusion
holds for the analytic theory if its descendant tensors are
identified with these tensors by a unit-preserving graded
isometry.
\end{thm}
\begin{proof}
Take ordered homogeneous old insertions. By
Proposition~\ref{p:osc} every numerical tensor needs
$2h=N$. Each summand of the inverse tensor adds weights
summing to $m$ and total dimension $2m$. Thus in an unbalanced
equation every term is zero. For a separating product, each
individual factor must itself be balanced. This argument uses
the Euler operation alone, including for odd $N$. If the common index $j=N-\chi-h$ is negative,
the bidegree rule gives zero on the extra-point space and
on every tail. It also gives zero on each bridge since the
indices of its arms sum to $j$. In the remaining case the
total evaluation rank is even and
Proposition~\ref{p:paired} applies. Represent the
Hodge-graded classes by the symbols of Proposition~\ref{p:osc}. Multiply the class of Section~\ref{s:class} by the lifted old
descendants, the normalization \eqref{balnorm} and \eqref{jet}.
The field determinants cancel by \eqref{eq:freeB}. The
ordinary specialization is the Kiem--Li spin integral by
Proposition~\ref{p:relative-euler} and the filtered period
calculation. This holds on the spin base, so it applies also to
normalizations and exterior products. At $a=0$ only $t=0$
contributes. The coefficient is
$R_k(s)\psi_x^{k+1}$ and $x$ is the unit.

At $a=1$ use Section~\ref{s:audit}. The middle component
has only constant fixed fields in its logarithmic frame.
The projected differential pairing there is zero on these
constants. The two row frames of Lemma~\ref{l:node3} are
obtained by eliminating these fields, with value factor
$w^{-q_i}$ and variation factor $w^{1-q_i}$ as in
\eqref{rows}. The branch pairings are the ordinary ones
with the smoothing conormals projected out. On a bridge
Proposition~\ref{p:global}, Lemma~\ref{l:node3}
and the disc computation give
\[
 w^{-1+\age(\gamma)-Q}\,w^{m-h_a}=w^{p_a-1}.
\]
For a tail Lemma~\ref{lem:pivot} gives $w^{h_l}$ in
addition to the source and disc factors. The character at $1$
is $\gamma_l^{-1}$. With $n$ variables and $m$ fixed ones,
$\age(\gamma_l^{-1})=n-m-\age(\gamma_l)$, so the exponent is
\begin{equation}\label{correct-tail}
 -1+\age(\gamma_l^{-1})-Q+h_l
       =n-1-Q-\age(\gamma_l)-m+h_l=e-p_l .
\end{equation}
The lifted cotangent powers have the values used in
Section~\ref{s:audit}. None of the finite frame averages changes
a weight. Lemma~\ref{l:mass} gives multiplicity one for
each ordered sector after the frame average and the
normalization in \eqref{norm}. The ordered sum has the
factor $1/2$.

It remains to keep track of the dimensions for balanced
terms. On the extra-point space the required equality is
$j+\sum_l m_l+3=\dim S$. On a tail the dimension drops
by one, $j$ stays fixed and the remaining cotangent exponent
at the attachment must be $m_l+2$. On a bridge the dimension
drops by two and the total exponent at the two flags must
be one. Indeed the two extra flags increase $(N,h,\chi)$
by $(2m,m,m)$, leaving $j$ fixed. If the equality on $S$
fails then all the numerical terms vanish by these same
counts. Multiplication of the exterior
exponentials on distinct components uses the binomial
formula with the factorials of \eqref{or}. To make the
factorization precise, apply the ordinary paired formula on
the direct sum of the arms. The integrand
$\exp(\Xi-\mathsf QT_0)$ factors, the paired projection has
even blocks, and the real fiber dimensions are even.
Reordering the volumes gives exactly the Koszul sign of the
ordered splitting. If the two components are unbalanced,
each projected arm of the wrong bidegree has zero integral.
For balanced components the two scalar comparisons in
\eqref{balnorm} multiply, as do the two traces. The
conversion in Section~\ref{s:odd} then gives the assertion
for the ordered homological inputs. Now \eqref{ct} gives
\eqref{eq:goal} for $k=2$.

For completeness, the same argument proves string directly.
Work on the zero neighborhood $t=0$ with the same field
class and with the extra jet replaced by $1$, of exterior
degree zero. The two source projections again agree. At
$a=0$ the inserted class is the primary unit. At $a=1$ each
tail contributes its unchanged arm operation since $w=1$.
For nonzero terms we now need $j+\sum_l m_l=\dim S$.
The inverse tail normal factor supplies precisely the
coefficient $\psi_l^{m_l-1}$ when $m_l\ge1$ and nothing when
$m_l=0$. A bridge would require the two powers to sum to
$-2$, so gives zero. The degree ratios are unchanged. This
is the connected string equation for stable old lists.
For $(g,n)=(0,2)$ the triple with the unit is precisely
the metric defining the string quadratic. For $(1,0)$ the
unit class has degree zero on the one-dimensional base
and integrates to zero. The other unstable cases are empty.
This proves $L_{-1}\cA=0$. The commutators in
Section~\ref{s:intro} now give all the remaining equations.
Conjugation by a graded isometry transports every term.
\end{proof}

\section{An independent genus-one calculation}\label{s:ell}
We compute all coefficients of the genus-one Virasoro equations
whose old insertions are descendants of the unit. The two internal
flags can be broad and odd. This calculation uses neither the
nodal comparison of Proposition~\ref{p:global} nor a gluing
axiom for the cosection operation. It also measures the effect
of changing the stabilization in \eqref{norm}.

Write $H$ for the invariant state space,
$\chi_H=\operatorname{sdim}H$, $u=b_{\one}=(1-c)/2$, $s=1+u$.
We will use the identity
\begin{equation}\label{eq:elltrace}
       \str_H\big(b(1-b)\big)=\frac{3-c}{12}\chi_H
\end{equation}
of \cite[Proposition 1.2]{HS}. Exchanging the two Hodge indices
does not change this supertrace.

\subsection{The unit on an elliptic curve}

\begin{prop}[Elliptic unit class]\label{prop:mass}
For $n\ge1$ the degree-zero value of $\Omega_{1,n}(\one^n)$ is
\[
 B=\frac1l\sum_{\sigma,\tau\in G}
         \prod_{i:\,\sigma_i=\tau_i=1}\big(1-q_i^{-1}\big)
   =\chi_H .
\]
The corresponding value for $\Omega^{\rm av}$ is $\chi_H/l$.
\end{prop}
\begin{proof}
Compute over a smooth elliptic curve. Each unit marking can be
coarsened, removing its log pole from every weight-one monomial.
After choosing a nonzero differential the spin lifts are $G$-torsors,
parametrized by the holonomies $(\sigma,\tau)\in G^2$, with constant
automorphism mass. Rigidifications cancel in the average. A nontrivial
degree-zero line is acyclic. The common fixed coordinates $I$ give
one field and one obstruction each. Locally on the smooth locus the
ranks are constant on each such sheet. Here $\chi=0$, and in a
minimal presentation the field equation is zero while the cosection
is the gradient of $W_I$, by the Serre pairing. This calculation can
also be made by splitting off the acyclic pairs from a two-term
resolution on the smooth locus.

For $I\ne\varnothing$, the restriction $W_I$ to the common fixed
space has an isolated critical point. Indeed at a common fixed vector the gradient is a common fixed covector, so its vanishing
on the fixed subspace implies its total vanishing. The length of its
Jacobian algebra is $\prod_{i\in I}(1-q_i)/q_i$, by the weighted
Hilbert series of the regular sequence of partial derivatives.
The local Euler degree of the conjugate gradient is this length
times $(-1)^{|I|}$, since conjugation reverses the real orientation
in each complex coordinate. Multiplication by $-1$
does not change real orientation. The empty fixed space contributes
one. Each of the $l^2$ pairs has mass $1/l^2$ in the degree
average. Multiplication by $l$ gives the first formula. With only units the class has degree zero, so the smooth
value determines the class on the compactification.

For the other equality, fix $\sigma$ and take the $\tau$-trace on
the Jacobian space of $W_\sigma$ including its volume. By the
equivariant Koszul resolution, using the pullback convention on
coordinates and a weight variable $z$, this trace is the limit at
$z=1$ of
\[
 \prod_{i:\,\sigma_i=1}\left(\tau_i z^{q_i}
       \frac{1-\tau_i^{-1}z^{1-q_i}}{1-\tau_i z^{q_i}}\right).
\]
The factor tends to $-1$ if $\tau_i\ne1$ and to $q_i^{-1}-1$
otherwise. Multiplication by $(-1)^{\dim\Fix(\sigma)}$ gives the
summand in the proposition. Averaging over $\tau$ projects to
invariants and summing over $\sigma$ gives $\chi_H$.
\end{proof}

\subsection{The rational vertices}
Recall the sector condition on a spin curve of genus $g$ with
$h$ markings. For each spin line the integer
\[
        q_i(2g-2+h)-\sum_{a=1}^h\theta_i(\gamma_a)
\]
is the degree of its coarse line on a smooth curve. Exponentiating
gives $\prod_{a=1}^h\gamma_a=J^{2g-2+h}$. We only use the
condition on each connected vertex separately.

For a pair of inverse flags and any positive number of additional
units in genus zero, the class is the constant $\eta$ on the two
flags. Indeed on coarsening the units, the fixed lines have coarse
degree zero and the others degree $-1$. On a smooth rational curve
the fixed sections are constants in the logarithmic frame for
the two flags. Their evaluations satisfy $Y=IX$ up to a group
element, where $I_i=\exp(\pi i q_i)$. The free presentation is
the graph equation with its divided difference cosection from
Section~\ref{s:graph}. Its value on invariant inputs is the unit
triple. Since $N=2m$ and $\chi=m$ for $m$ fixed coordinates,
the output degree is zero, which proves the formula on the
compactification. The sector condition forces the flags to be
inverse. Counting a unit as one of these flags also gives the
case of a single arbitrary flag and at least two units.

\subsection{All modes on unit descendants}
For either stabilization let $V_{k,g}$ denote the coefficient
of $\hbar^{2g-2}$ in $\cA^{-1}L_k\cA$. We take the coefficient
of a labelled list by differentiation at the origin, using the
order convention of Section~\ref{s:intro}.

\begin{prop}[Unit descendants]\label{prop:units}
For $\Omega$ and every $k\ge-1$, the restriction of $V_{k,1}$
to unit variables is zero.
\end{prop}
\begin{proof}
Set $F=\log\cA$. We restrict to unit variables \emph{after}
applying the operators. For a list of
$n$ old unit descendants of degrees $d_i$, $V_{k,1}$ for $k\ge0$
can be nonzero only if
\begin{equation}\label{eq:count}
                   \sum_i d_i=n-k .
\end{equation}
For the first two terms this is the dimension of the elliptic
moduli space with the inserted or raised descendant. For the
irreducible term the rational space has dimension $n-1$ and the
two flag powers add to $k-1$. In a separating term the elliptic
vertex with only one additional flag forces that flag to be in
sector $J$ by the sector condition. This sector is spanned by
the unit. The other flag is then paired with the unit, and both
classes have degree zero. The sum of the two dimensions is again
$n-1$.

For $k=0$, $n>0$, the dilaton equation for ordinary cotangent
integrals with constant coefficient $B$ gives cancellation because
$\sum_i(d_i+u)=ns$. At $n=0$ the two terms are
$-sB/24+\str_H(b(1-b))/4=0$ by Proposition~\ref{prop:mass} and
\eqref{eq:elltrace}. String with old units is ordinary string
with coefficient $B$ in genus one, including the vanishing of the
primary unit integral on $\M_{1,1}$.

We next justify the commutator on this restricted set of
coefficients. For $k\ge1$ put
$S=-\partial_{0,\one}+\sum_{i,a}t_{i+1}^a\partial_{i,a}$.
Expanding $[L_{-1},L_k]\cA$ gives
\[
 S V_k=-(k+1)V_{k-1}+\cA^{-1}[L_k,M_{V_{-1}}]\cA ,
\]
where $M$ denotes multiplication. The last term in genus one
vanishes on unit variables. In fact its first-order part tests
string in genus one with units. The second-order part has an
$\hbar^2$ factor. With both derivatives on $V_{-1}$ it tests
genus-zero string with at most two extra flags. With one derivative
on $V_{-1}$ and one on $F$, it tests genus-zero or genus-one string
with a single extra flag. In genus zero these statements follow from
the degree-zero graph calculation above and ordinary string, with
the metric term canceling the unstable two-input exception. In genus
one a single extra flag must be the unit or all terms vanish by the
sector condition. This proves the asserted vanishing of the commutator
correction, without differentiating an equality known only on the
unit variables.

Now induct on $k\ge1$, and for fixed $k$ on $n$. By
\eqref{eq:count} a contributing list must contain a primary unit.
Take the coefficient of the list with that primary removed in
$S V_k=-(k+1)V_{k-1}$ at genus one. The first derivative gives minus
the desired coefficient. The other terms either lower $n$ at the
same $k$, or lower $k$. For $n=0$ the dimension condition excludes
every $k>0$. This completes both inductions.
\end{proof}

\subsection{The error for ordinary degree}
\begin{prop}\label{p:avg}
Let $k\ge1$, $n\ge1$ and $A=(\tau_{d_1}(\one),\ldots,\tau_{d_n}(\one))$.
For $\Omega^{\rm av}$ write $\mathcal E_k(A)$ for the genus-one
coefficient of $V_k$ on $A$, equivalently the right side minus
the left side of \eqref{eq:goal}. It vanishes unless
$\sum_i d_i=n-k$. In the latter case
\begin{equation}\label{eq:averror}
 \mathcal E_k(A)=
   \left(1-\frac1l\right)
   \frac{k(k+1)(n-1)!}{48\prod_i d_i!}\,(3-c)\chi_H .
\end{equation}
\end{prop}
\begin{proof}
The two genus-one values in Proposition~\ref{prop:mass} differ
by the factor $1/l$. The genus-zero classes agree. Consequently
the leading term, the raised terms and the separating products
for the average all carry $1/l$ times their values for $\Omega$.
The irreducible term is unchanged. By
Proposition~\ref{prop:units} the error is therefore $1-1/l$
times the irreducible term. The dimension condition is
\eqref{eq:count}.

For $i+j=k-1$ the ordinary integral on $\M_{0,n+2}$ is
$(n-1)!/(i!j!\prod_a d_a!)$. The contraction of the inverse
metric with the two ordered flags gives a supertrace. Thus the
irreducible term equals
\[
 \frac{(n-1)!}{2(k-1)!\prod_a d_a!}\,
 \str_H\left(\sum_{i=0}^{k-1}(-1)^{i+1}
           \binom{k-1}{i}R_k(-i-b)\right).
\]
For the backward difference $\nabla f(x)=f(x)-f(x-1)$
we have $\nabla R_k=(k+1)R_{k-1}$. Hence the sum inside the
supertrace is
\[
 -\nabla^{k-1}R_k(-b)
       =-\frac{(k+1)!}{2}R_1(-b)
       =\frac{(k+1)!}{2}b(1-b).
\]
Substituting \eqref{eq:elltrace} gives \eqref{eq:averror}.
\end{proof}

For two old primary units in the second equation,
\[
 \mathcal E_2(\one,\one)=
      \left(1-\frac1l\right)\frac{3-c}{8}\chi_H .
\]
For comparison one can read this off directly from
\eqref{eq:second}. Write $R=R_2$, $C(x)=-R(-x)$ and let $B_*$
be the chosen elliptic value. The irreducible term is
$\str_H C(b)$ since $\int_{\M_{0,4}}\psi=1$. The rational
component in the separating term has both units and the primary
flag of grading $1-u$. All elliptic integrals reduce by string to
$1/24$. Thus the residual is
\[
 \str_H C(b)-\big(R(1+u)-2R(u)-C(1-u)\big)B_*/24 .
\]
Using $C(z)+C(1-z)=3z(1-z)$ and \eqref{eq:elltrace} gives
$\str_H C(b)=(3-c)\chi_H/8$, and the parentheses equal
$3(3-c)$.

For example, for the Fermat quartic in four variables with
$G=\langle J\rangle$, the narrow states have gradings
$-1/2,1/2,3/2$. In the identity sector the same gradings have
multiplicities $1,19,1$, by the Jacobian Hilbert series
$(1+z+z^2)^4$ in ordinary polynomial degree. The narrow
contribution is $-15/8$ and the broad contribution is $39/8$.
Their sum is three, giving $\mathcal E_2(\one,\one)=9/4$
for the ordinary average.

The test is insensitive when $c=3$ or $\chi_H=0$.
For $W=X^r$, $G=\mu_r$, $r\ge3$, there are $r-1$
narrow states and no invariant identity-sector state. In
Proposition~\ref{prop:mass}, $r^2-1$ holonomy pairs contribute
one and the trivial pair contributes $1-r$. Thus $B=r-1$,
$B_{\rm av}=(r-1)/r$, and
\[
 \mathcal E_2(\one,\one)=\frac{(r-1)(r^2-1)}{4r^2}.
\]
For the cubic this is $4/9$.

More generally, substituting $\Omega=l^g\Omega^{\rm av}$ in
\eqref{eq:goal} gives a common factor $l^g$ for every connected
genus-$g$ term and every separating product. Only the irreducible
term has factor $l^{g-1}$. The modified connected recursion for
the average therefore has multiplier $1/l$ on that term in
every genus.

\section{Further checks and scope}\label{s:checks}

\subsection{A test detecting the broad-tail pivot}
Let $R=R_2$, $C(x)=-R(-x)$ and $u=b_{\one}$. Use five
labelled old inputs in genus zero, three primary units and two
even primary broad states $A,B$ with pairing one and gradings
$b,1-b$. The single top cotangent integrals on pointed rational
curves are one. The ten choices on the side of the primary
node flag have four types. There are three pairs of units,
three pairs of a unit and $A$, three of a unit and $B$, and
the pair $A,B$. By the rational calculation of Section~\ref{s:ell}
and the inverse pairing the defect
is
\begin{align*}
 &-R(1+u)+3R(u)+R(b)+R(1-b)\\
 &\qquad+3C(1-u)+3C(1-b)+3C(b)+C(u)=0.
\end{align*}
The identity holds as a polynomial. If the first factor in
\eqref{tailpivot} is omitted, the tail exponent drops by $m$
and \eqref{ct} replaces $b$ by $b+m$ at both broad markings.
In the quartic example of Section~\ref{s:ell} take two paired
forms of weight two in the identity sector.
Then $m=4$, $b=1/2$. The incorrect defect is
$2R(9/2)-2R(1/2)=318$. Thus agreement at $w=1$ misses a
detectable error in the descendant equation.

\subsection{A check on the grading convention}
Set $A=(\one,\one,\one,\one,f)$ in genus zero with $f$ dual
to the unit. The four choices of $(\one,f)$ on the primary
side of the node force that flag to be the unit. The six choices
of $(\one,\one)$ force its dual. Thus
\[
 -R(1+u)+4R(u)+R(1-u)+4C(u)+6C(1-u)=0 .
\]
If the first flag is assigned $b_a-i-1$ in the rising
product instead of $-i-b_a$, as on a literal reading of the
arXiv display \cite[(0.9)]{HS} with $m=-i-1$, the two
$C$-coefficients are exchanged. The defect becomes
$c(1-c^2)/2$, equal to $4/27$ for $X^3$. This explains the
use of \cite[(2.5)]{T} in the statement. The check concerns
only that ordering of labels in the displayed formula.

\subsection{Scope and computational checks}
The theorem concerns the signed cosection operation, the second
normalization of \eqref{norm} and the metric of the unit triple.
For the analytic theory the comparison of \cite[Proposition 5.5
and Theorem 5.6]{CLL} covers narrow insertions. Even when the old
insertions are narrow, the normalization of a node can have broad
flags. The weighted contraction in \eqref{eq:second} requires
the graded identification in Theorem~\ref{t:kl} or a separate
comparison of these contractions.

The need to retain the full third neighborhood can be seen
directly. For $a=1$ and $x=-s-\lambda-2$, differentiation
of \eqref{ct} gives
\[
 \CT_t\left(\Phi_3 w^\lambda\sum_{\nu=0}^3d_\nu t^\nu\right)
      =R_2(x)d_0-R_2'(x)d_1+R_2''(x)d_2-6d_3.
\]
Thus agreement on the reduced base would leave three coefficients
undetermined.

The accompanying \texttt{FJRW\_supported\_trace\_checks\_v11.py}
uses Python 3.10 or later and SymPy with assertions enabled.
Running it without options performs all checks. The option
\texttt{--trace-only} selects the finite duality, differential,
bridge and matrix-ideal calculations. The option
\texttt{--elliptic-only} selects the elliptic, odd-pair and
unit-descendant calculations.
\begin{center}
\small
\renewcommand{\arraystretch}{1.13}
\begin{tabular}{@{}p{.32\linewidth}p{.62\linewidth}@{}}
\toprule
Calculation & Exact tests\\
\midrule
Finite adjunction &
680 monomials, 480 bridge inputs and 126 stabilizations.
Early evaluation loses 90 of the 680 answers.\\
Differentials &
384 monomials, 1,536 dual arguments, 6,144 unmatched bridge
inputs and 28,672 chain identities on the enlarged resolution.\\
Universal incidence scheme &
Both annihilators in \eqref{incidence-ann} by elimination over
$\mathbb Q$ in ranks one through three.\\
Parity and elliptic mass &
682 ordered odd-pair examples and 45 Fermat pairs with the
invariant Jacobian character computed separately.\\
Unit descendants &
450 genus-one coefficients through seven old markings. Direct
cotangent integrals give 300 nonzero errors in
\eqref{eq:averror}.\\
\bottomrule
\end{tabular}
\end{center}
\smallskip
For the last row we take $W=\sum_{i=1}^m X_i^r$ and
$G=\langle J\rangle$ with
\[
 (r,m)=(3,1),(4,2),(3,3),(4,4),(3,5),(5,5).
\]
We test all $1\le k\le n\le7$ and all sorted degree lists
satisfying \eqref{eq:count}. The genus-zero integrals use the
multinomial formula. The elliptic integrals use only ordinary string, dilaton
and $\int_{\M_{1,1}}\psi_1=1/24$. The program sums over labelled
splittings before comparing with the formula. The full suite also
checks residue and determinant signs, the third jets, commutators
and a genus-two point coefficient. The geometric comparison of
the supported maps is proved in Sections~\ref{s:class},
\ref{s:node} and \ref{s:kl}.

\clearpage
\appendix
\section{Notation for the two traces}\label{s:notation}
The left column uses the symbols of Sections~\ref{s:class}
and \ref{s:kl}. In the last three rows the flags are ordered
$X,Y$ and $m$ is the dimension of the fixed space at one flag.
\begin{center}
\small
\renewcommand{\arraystretch}{1.16}
\begin{tabular}{@{}p{.205\linewidth}p{.615\linewidth}r@{}}
\toprule
Symbol & Role in the calculation & Formula\\
\midrule
$U,M$ & Fields and variations, of common index $\chi$, with
twists $\tw^{-q_i}$ and $\tw^{1-q_i}$. & \S\ref{s:det}\\
$M_-, B$ & Fiber of evaluation of $M$ at the old markings and
its shifted dual $B=M_-^\vee[-1]$. & \eqref{dual}\\
$\theta,Z,\zeta$ & Gradient section, its derived zero and the
difference of the two paths to zero. & \eqref{loopclass}\\
$\epsilon_B$ & Orientation of the gradient zero, pulled back
along $\theta$ before applying the field trace. & \eqref{or}\\
$\mathcal H_0,\omega_U$ & Local cohomology at the zero fields
and the dualizing line used in the weight-zero trace. & \eqref{weighttr}\\
$R_{\fl},\Delta$ & $\det M\otimes(\det U)^{-1}$ and the ratio
$\omega_B\otimes\omega_U^{-1}$ of the two dualizing lines. & \eqref{eq:freeB}\\
$N,h,j$ & Total evaluation dimension, weight including the
volume and selected exponent $j=N-\chi-h$. & \eqref{eq:broadtype}\\
$g,\widetilde g$ & Paired projection and its finite adjoint.
Substitution of the gradient acts on the adjoint. & \eqref{keepdual}\\
\midrule
$D,D'$ & Value and variation matching matrices, with $D'=wD$. & \eqref{rows}\\
$\mathfrak t_C,\mathfrak t_N$ & Matched and normalized algebraic
traces before the scalar in \eqref{balnorm}. & \eqref{globeq}\\
$L$ & Gradient comparison $D'L_{F_0}(DX,Y)$.
Its determinant supplies the polynomial part of the two-flag
tensor. & \eqref{eq:nodeweighted}\\
\bottomrule
\end{tabular}
\end{center}
The cohomological shift in $\Delta$ is $N-2\chi$. On cutting
a bridge, $(N,\chi,h)$ increases by $(2m,m,m)$, so both the
shift and $j$ are unchanged. The sign $(-1)^{\binom m2}$ in
\eqref{globeq} comes from the paired ordering. The factor
$(-1)^m(2\pi i)^{-m}$ comes from the ratio of \eqref{balnorm}
on the two lists.

\end{document}